\documentclass{lmcs}

\usepackage{amsmath}
\usepackage{amssymb}
\usepackage{amsthm}
  \theoremstyle{definition}
    \newtheorem{para}{}[section]
    \newtheorem{definition}[para]{Definition}
    \newtheorem{example}[para]{Example}
    
  \theoremstyle{plain}
    \newtheorem{lemma}[para]{Lemma}

    \newtheorem{theorem}[para]{Theorem}
    \newtheorem{proposition}[para]{Proposition}
    \newtheorem{myfact}[para]{Fact}

\usepackage{stmaryrd}
\usepackage{tikz}
  \usetikzlibrary{arrows,arrows.meta}
  \usetikzlibrary{decorations.pathmorphing}
\usepackage[dvipsnames]{xcolor}
\usepackage{multicol}
\usepackage{nicefrac}
\usepackage{booktabs}
\usepackage{doi}

\usepackage{fontawesome5}
\newcommand{\expl}{\scalebox{.8}{\text{\faBomb}}}

\newcommand{\mc}{\mathcal}
\newcommand{\mo}{\mathfrak}
\newcommand{\mb}{\mathbb}
\newcommand{\alg}[1]{\mathbf{#1}}
\renewcommand{\iff}{\quad\text{iff}\quad}
\renewcommand{\phi}{\varphi}
\renewcommand{\epsilon}{\varepsilon}
\newcommand{\subsetsim}{\mathrel{\raisebox{-0.25ex}{$\substack{\textstyle\subset\\[-0.2ex]\textstyle\sim}$}}}
\newcommand{\CK}{\mathsf{CK}}
\newcommand{\WK}{\mathsf{WK}}
\newcommand{\IK}{\mathsf{IK}}

\newcommand{\Prop}{\mathrm{Prop}}
\newcommand{\Lan}{\mathcal{L}_{\Box\Diamond}}
\DeclareMathOperator{\up}{up}
\newcommand{\llb}{\llbracket}
\newcommand{\rrb}{\rrbracket}
\newcommand{\seq}{\vdash}
\newcommand{\axSL}{\mathsf{SL}}
\newcommand{\seg}{S}
\newcommand{\suff}{\text{-suff}}
\DeclareMathOperator{\FC}{FC}
\DeclareMathOperator{\uf}{uf}

\renewcommand{\int}{\mathrm{int}}

\usepackage{mathtools,scalerel}
\newsavebox{\foobox}
\newcommand{\slantbox}[2][.4]{\mbox{%
        \sbox{\foobox}{#2}%
        \hskip\wd\foobox
        \pdfsave
        \pdfsetmatrix{1 0 #1 1}%
        \llap{\usebox{\foobox}}%
        \pdfrestore
}}
\newcommand\rmath[2][0mu]{\ThisStyle{\reflectbox{\slantbox[-.46]{%
  $\SavedStyle{\mkern#1#2\mkern-#1}$}}}}

\newcommand{\RR}{\rmath[1mu]{R}}

\newcommand{\myitem}[1]{%
    \renewcommand{\labelenumi}{\textup{(\theenumi)}}
    \renewcommand{\theenumi}{#1}
    \item%
  }

\newcommand{\axref}[1]{\text{\eqref{#1}}}

\usepackage{wasysym}
\let\oldDiamond\Diamond
\renewcommand{\Diamond}{%
  \mathchoice{\raisebox{-.9pt}{$\displaystyle\oldDiamond$}}
             {\raisebox{-.9pt}{$\oldDiamond$}}
             {\raisebox{-0.5pt}{$\scriptstyle\oldDiamond$}}
             {\raisebox{-0.2pt}{$\scriptscriptstyle\oldDiamond$}}}

\newcommand{\dbox}{\mathord{\Box\kern-1.2ex\cdot\kern.55ex}}
\newcommand{\ddiamond}{\mathord{\Diamond\kern-1.25ex\cdot\kern.6ex}}

\newcommand{\AxInst}[1]{\mathcal{I}(#1)}

\newcommand{\tikzarrow}{%
  \mathrel{\tikz[baseline=-0.6ex]\draw[-latex] (0,0) -- (1em,0);}%
}

\newcommand{\tikzcircarrow}{%
  \mathrel{\tikz[baseline=-0.6ex]\draw[-Circle] (0,0) -- (1em,0);}%
}

\newcommand{\AND}{\mathbin{\wedge}}

\newcommand{\IMPLIES}{\mathbin{\to}}
\newcommand{\IMP}{\IMPLIES}

\newcommand{\DIA}{\Diamond}
\newcommand{\BOX}{\Box}
\newcommand{\bottom}{\mathord{\bot}}
\newcommand{\BOT}{\mathord{\bottom}}

\newcommand{\canrel}[1][\Lambda]{R_{#1}}
\newcommand{\canirel}[1][\Lambda]{\subsetsim_{#1}}
\newcommand{\cansset}[1][\Lambda]{\canirel[\Lambda]}

\newcommand{\bset}[1]{\{ #1\}}

\newcommand{\bomb}{\expl}
\newcommand{\canbomb}[1][\Lambda]{\bomb_{#1}}
\newcommand{\kax}[1]{%
  \ifnum#1=1 \mathsf{K}_{\BOX}%
  \else\ifnum#1=2 \mathsf{K}_{\DIA}%
  \else\ifnum#1=3 \mathsf{C}_{\DIA}%
  \else\ifnum#1=4 \mathsf{I}_{\DIA \BOX}%
  \else\ifnum#1=5 \mathsf{N}_{\DIA}%
  \fi\fi\fi\fi\fi
}

\newcommand{\lang}{\mathcal{L}_{\BOX \DIA}}
\newcommand{\IPL}{\mathsf{IPL}}

\def\BaseUrl{https://ianshil.github.io/CK}
\newcommand{\rocqdoc}[1]{\href{\BaseUrl/#1}{\raisebox{-0.6mm}{\includegraphics[height=0.8em]{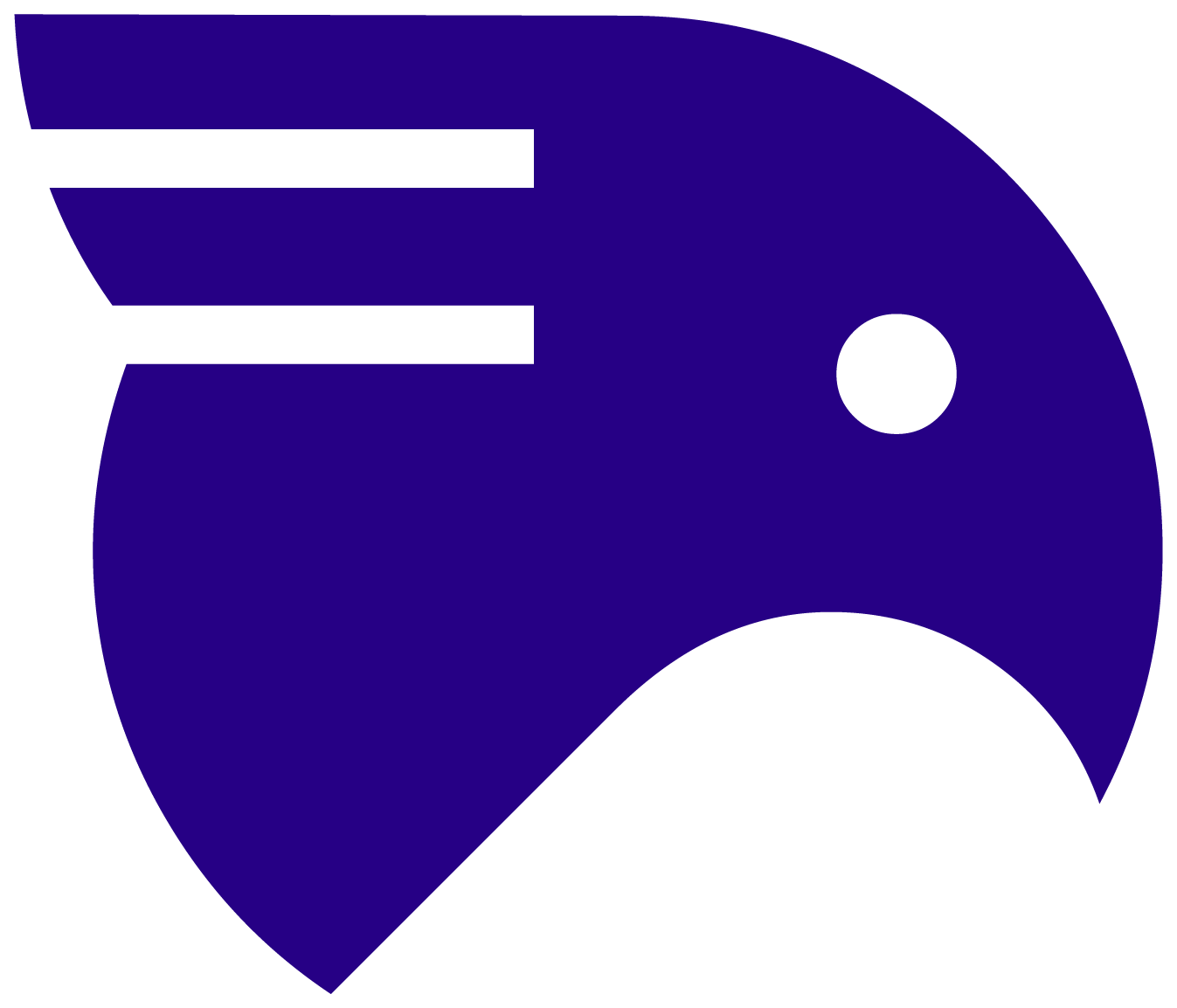}}}}

\begin{document}

\title[Canonicity chronicles for constructive modal logics]
      {Canonicity chronicles for constructive modal logics}

\author[J.~de Groot]{Jim de Groot}
\address{University of Bern, Bern, Switzerland}
\email{jim.degroot@unibe.ch}

\author[P.~Padhiar]{Paaras Padhiar}
\address{University of Birmingham, Birmingham, United Kingdom}
\email{pxp367@student.bham.ac.uk}

\author[I.~Shillito]{Ian Shillito}
\address{University of Melbourne, Melbourne, Wurundjeri Woi Wurrung Country, Australia}
\email{ian.shillito@unimelb.edu.au}

\begin{abstract}
  \noindent
  We give a canonical model construction for the constructive
  modal logic $\CK$ and prove canonicity for a wide variety of
  axioms. Any extension of $\CK$ with canonical axioms then comes
  equipped with a sound and strongly complete relational semantics.

  We prove canonicity for the axioms separating $\CK$ from
  the intuitionistic modal logics $\WK$ and $\IK$, for a class of
  Sahlqvist-like formulas, and for certain classes of
  Scott-Lemmon axioms including the $\nicefrac{3}{4}$-Scott-Lemmon axioms.
  In particular, this yields a uniform strong completeness result for
  intuitionistic modal logics extending $\CK$, $\WK$ and $\IK$
  with any of the axioms describing the modal cube or their duals.
\end{abstract}

\maketitle

\section{Introduction}
Modal logics extend propositional logics with modal operators
that can be used to describe concepts such as necessity, provability and knowledge~\cite{Boo93,Sim94,StePaiAle15}.
When working over a classical propositional base, for each modal operator
we can define a dual modal operator, similar to the (De Morgan) duality between conjunction and disjunction, and between the universal and existential quantifiers in first-order logic.
Concretely, the (De Morgan) dual of a modal operator $\Box$ is given by $\Diamond := \neg\Box\neg$,
and can be used to represent dual notions such as possibility, consistency and compatibility.

When switching to an intuitionistic setting, the duality between conjunction and disjunction ceases, and in intuitionistic first-order logic the quantifiers are no longer dual.
This raises the question to what extent modal operators $\Box$ and $\Diamond$ should be related over an intuitionistic propositional base.

  This question has given rise to a wide range of intuitionistic modal logics, many of which are analogues of the same classical modal logic.
  On one end of this spectrum we find logics with just one primitive modality 
  $\Box$, such as those studied by Ono~\cite{ono_intuitionistic_1977} and Goldblatt~\cite{goldblatt_grothendieck_1981}.
  Similarly, logics studied by Bull~\cite{bull_modal_1965}
  and Bo\v{z}i\'{c} and Do\v{s}en~\cite[Section~11]{bozic_models_1984}
  use $\Box$ as a primitive operator and define
  $\Diamond$ as $\neg\Box\neg$, where $\neg$ now denotes intuitionistic negation.
  On the other end lie logics in which $\Box$ and $\Diamond$ are completely unrelated, such as those studied by
  Sotirov~\cite[Section~4]{Sot84} and Wolter and Zakharyaschev~\cite[Section~2]{WolZak99}.

  But between these extremities there exists a rich landscape of
  intuitionistic modal logics in which the relation between
  $\Box$ and $\Diamond$ is more subtle.
  One of these is the \emph{constructive modal logic} $\CK$~\cite{bellin_extended_2001}.
  This logic can be obtained by restricting a sequent calculus for the classical normal modal logic $\mathsf{K}$ to single conclusions.
  Alternatively, $\CK$ can be characterised by extending an axiomatisation of intuitionistic propositional logic ($\IPL$) with
  \begin{enumerate}
    \setlength{\itemindent}{2em}
    \myitem{$\mathsf{K_{\Box}}$}
          $\Box(\phi \to \psi) \to (\Box \phi \to \Box \psi)$
    \myitem{$\mathsf{K_{\Diamond}}$}
          $\Box(\phi \to \psi) \to (\Diamond \phi \to \Diamond \psi)$
  \end{enumerate}
  This logic was introduced in~\cite{bellin_extended_2001},
  based on ideas dating back to~\cite{prawitz_natural_1965}.
  It was further studied in e.g.~\cite{mendler_constructive_2005,MenSch11,arisaka_nested_2015,AccCatStr21,AccStr22}.
  Extending $\CK$ with the axiom
  \begin{enumerate}
    \setlength{\itemindent}{2em}
    \myitem{$\mathsf{N}_{\Diamond}$}\label{ax:Nd}
          $\Diamond\bot \to \bot$
  \end{enumerate}
  yields a logic known as \emph{Wijesekera's constructive modal logic} $\WK$. 
  This is the propositional part of the predicate logic $\mathsf{CCDL}$~\cite{Wij90}, and
  can be used to represent states with partial knowledge~\cite{WijNer05}.

  Another well-studied intuitionistic analogue of classical modal
  logic is known as \emph{intuitionistic modal logic}, $\IK$.
  This logic was introduced by Fischer Servi~\cite{fischer_servi_modal_1977,Fis81},
  and further studied by Plotkin and Stirling~\cite{plotkin_framework_1986}, Ewald~\cite{Ewa86}, Simpson~\cite{Sim94} and others~\cite{GalSal10,Str13,MarStr14,GirEA24,GaoGirOli26,almeida_fischer-servi_2026,GroMarSte26}.
  It can be viewed as the set of formulas whose
  standard translation is derivable in \emph{intuitionistic} first-order
  logic~\cite{Sim94}, or equivalently, whose translation into a suitable
  classical bimodal logic is derivable~\cite{fischer_servi_modal_1977}.
  Axiomatically, it extends $\WK$ with the axioms:
  \begin{enumerate}
    \setlength{\itemindent}{2em}
    \myitem{$\mathsf{C}_{\Diamond}$}\label{ax:Cd}
          $\Diamond(\phi \vee \psi) \to (\Diamond\phi \vee \Diamond\psi)$
    \myitem{$\mathsf{I}_{\Diamond\Box}$}\label{ax:Idb}
          $(\Diamond\phi \to \Box\psi) \to \Box(\phi \to \psi)$
  \end{enumerate}
  The similarities and differences between $\CK, \WK$ and $\IK$
  were explored in~\cite{das_intuitionistic_2023,GroShiClo25}.

  Motivations for investigating intuitionistic analogues of 
  classical modal logics range from mathematical curiosity to 
  philosophical and computer science applications.
  For instance, a multi-modal version of $\CK$ was
  used to model contexts in AI~\cite{mendler_constructive_2005},
  and $\WK$ arose as a logic for modelling parallel computation.
  
  Davies and Pfenning~\cite{DavPfe01} model staged computation
  using the extension of intuitionistic logic with an S4-box.
  This evolved into the logic $\mathsf{CS4}$~\cite{pfenning_judgmental_2001},
  which extends $\CK$ with S4-axioms for both modal operators:
  \begin{multicols}{2}
  \begin{enumerate}
    \setlength{\itemindent}{2em}
    \myitem{$\mathsf{T}_{\Box}$}\label{ax:Tb}
          $\Box\phi \to \phi$
    \myitem{$\mathsf{T}_{\Diamond}$}\label{ax:Td}
          $\phi \to \Diamond\phi$
    \myitem{$\mathsf{4}_{\Box}$}\label{ax:4b}
          $\Box\phi \to \Box\Box\phi$
    \myitem{$\mathsf{4}_{\Diamond}$}\label{ax:4d}
          $\Diamond\Diamond\phi \to \Diamond\phi$
  \end{enumerate}
  \end{multicols}
  \noindent
  This was further studied in \cite{AleEA01,bierman_intuitionistic_2000,Gol11}
  and (extended with $\axref{ax:Nd}$) in~\cite{Kob97}.
  Computational logic $\mathsf{CL}$~\cite{BenBiePai98,FarMen02} or 
  propositional lax logic $\mathsf{PLL}$~\cite{fairtlough_propositional_1997,Gol11}
  can be obtained by extending $\mathsf{CS4}$ with
  \begin{enumerate}
    \setlength{\itemindent}{2em}
    \myitem{$\mathsf{cT_{\Box}}$}\label{ax:cTb}
          $\phi \to \Box\phi$
  \end{enumerate}
  This collapses $\Box$ and strengthens $\Diamond$ to a modality that satisfies $(\phi \wedge \Diamond\psi) \to \Diamond(\phi \wedge \psi)$.
  Then $\Diamond$ has the flavour of both possibility and necessity, and
  formalises the notion of correctness up to constraints in hardware verification.

  Viewing the S4-modalities of $\mathsf{CS4}$ with $\IK$, rather than $\CK$,
  as the propositional basis yields the logic $\mathsf{IS4}$.
  This was already studied by Fischer Servi~\cite{fischer_servi_modal_1977},
  but has more recently been used to describe
  locality in a distributed computation~\cite{Moo03}.
  Extending this further with the axioms
  \begin{multicols}{2}
  \begin{enumerate}
    \setlength{\itemindent}{2em}
    \myitem{$\mathsf{5}_{\Box}$}\label{ax:5d}
          $\Diamond\phi \to \Box\Diamond\phi$
    \myitem{$\mathsf{5}_{\Diamond}$}\label{ax:5b}
          $\Diamond\Box\phi \to \Box\phi$
  \end{enumerate}
  \end{multicols}
  \noindent
  yields the logic $\mathsf{IS5}$~\cite{Pri57,Bul66,fischer_servi_modal_1977}, which lies at the basis of
  a foundational language for distributed programming~\cite{MurEA04,MurCraHar08}.
  In this setting, $\Box\phi$ represents mobile code of type $\phi$ that can be executed at any world, while
  $\Diamond\phi$ represents the address of a remote value of type $\phi$.

  Another axiom found in the literature is the deontic axiom
  \begin{enumerate}
    \setlength{\itemindent}{2em}
    \myitem{$\mathsf{D}$}\label{ax:D}
          $\Box\phi \to \Diamond\phi$
  \end{enumerate}
  which plays a role in (classical and intuitionistic)
  versions of deontic logic~\cite{DalGreOli22,von_wright_deontic_1951}.
  Classical deontic logic has a wide range of applications
  in computer science~\cite{wieringa_applications_1994}.
  The deontic axiom $\axref{ax:D}$ also appeared in the development
  of intuitionistic modal logics obtained by means of so-called
  2-sequent calculi~\cite{Mas93}.


  Each of the additional axioms mentioned above falls within the class of~\emph{Scott-Lemmon} axioms~\cite{lemmon_introduction_1977}.
  Scott-Lemmon axioms are also referred to as generalised Geach
  axioms~\cite{chagrov_modal_1997,fitting_cut-free_2015}, because they
  generalise the \emph{Geach axiom} $\DIA \BOX \phi \IMP \BOX \DIA \phi$.
  In general, Scott-Lemmon axioms are of the following shape:
  \begin{enumerate}
    \itemindent=3.5em
    \myitem{$\axSL_{m,n,k,\ell}$}\label{ax:SL} \;
            $\Diamond^m\Box^n \phi \to \Box^k\Diamond^{\ell} \phi$
  \end{enumerate}
  Scott-Lemmon axioms where $\ell = 0$ are known as
  $\nicefrac{3}{4}$-Scott-Lemmon axioms, and were investigated
  in~\cite{hein_purity_2005} as a large class of axioms, encompassing many
  standard axioms, for which labelled sequent calculi could be generated
  to closely match alternative deep inference systems.
%
  If additionally $n = 1$, then we obtain the \emph{path axioms} $\Diamond^m\Box \phi \to \Box^k \phi$~\cite{gore_correspondence_2011}.
  The \emph{dual path axioms} are obtained by taking $n = 0$ and $\ell = 1$,
  i.e.~they are formulas of the form $\Diamond^m \phi\to \Box^k\Diamond \phi$.

  Classically, the class of Scott-Lemmon axioms is well understood:
  all such axioms are Sahlqvist, hence they are canonical and come with
  (computable) local correspondents~\cite[Section 3.6]{blackburn_modal_2001}.
  Since their correspondents are so-called \emph{geometric formulas},
  the resulting logics can be given a labelled sequent calculus that
  is complete and cut-free~\cite{Neg05,Ram16}.

  In the intuitionistic setting, a fully labelled proof system
  was given in~\cite{marin_fully_2021} with a cut-elimination result.
  A generalisation of the semantic results for Scott-Lemmon axioms to intuitionistic modal logics
  based on $\IK$ was given by Plotkin and 
  Stirling~\cite{plotkin_framework_1986},
  who identified a sufficient frame condition and proved accompanying
  completeness results.
  However, these results do not readily carry over to $\CK$ or $\WK$.
  This is the gap we fill in this paper.

\paragraph{Contributions.}
  The goal of this paper is to prove soundness and completeness results
  for a wide variety of axiomatic extensions of $\CK$.
  To this end, we give a suitable canonical model construction and
  an accompanying notion of canonicity for axioms, such that
  extensions of $\CK$ with canonical axioms automatically give rise
  to soundness and strong completeness.

  First, we prove that the axioms separating $\CK$ from $\IK$ are all canonical,
  and thus provide a uniform completeness result for the logics
  studied in~\cite{GroShiClo25}, where three different canonical model
  constructions were used.
  Second, we show that d-persistent intuitionistic formulas, as well as the class of CK-Sahlqvist formulas identified
  in~\cite{GroShiClo26}, are all canonical.
  Finally, we prove canonicity for the class of $\nicefrac{3}{4}$-Scott-Lemmon axioms, and extend this to the class of Scott-Lemmon axioms for which
  $\ell = 1$.
  In particular, this encompasses both the path axioms and the dual
  path axioms, as well as all axioms described in the modal cube and their duals.
  
All the results in this paper are mechanised in the proof assistant Rocq~\cite{rocq}.
This mechanisation extends a growing library on logics above $\CK$ (\url{https://github.com/ianshil/CK}), spanning axiomatic calculi, Kripke and algebraic semantics, sequent calculi, decidability, admissibility of cut, uniform interpolation, completeness proofs via canonical model constructions, and correspondence results à la Sahlqvist.
The extension to this library representing the results exclusive to this paper 
has been \emph{automechanised}, i.e.~mechanised by AI, but under close supervision
of the third author.
Throughout this paper, definitions and results are accompanied by a clickable symbol~\rocqdoc{toc.html}~leading to an online-readable version of their Rocq implementations and proofs.

\paragraph{Outline of the paper.}
We start by introducing in Section~\ref{sec:prelims} the syntax, axiomatic systems and Kripke semantics for the logics we consider. 
There, we notably spend some time elaborating a canonical model construction parametric in a set of axioms, the keystone of our paper.
In Section~\ref{sec:CKIK} we show that commonly considered axioms between the logics $\CK$ and $\IK$
are valid on their respective canonical frames, i.e.~they are \emph{canonical}.
In Section~\ref{sec:super} we show that all d-persistent intuitionistic formulas are canonical, thus providing a large class of canonical non-modal formulas.
In a similar vein, we show in Section~\ref{sec:Sahl} that members of a certain class of formulas,
called \emph{CK-Sahlqvist formulas}, also are canonical.
We consider a significant subclass of the Scott-Lemmon axioms in Section~\ref{sec:34SL},
showing again their canonicity, and thereby establishing a generic way to semantically capture
these axioms via frame conditions.
Finally, we conclude in Section~\ref{sec:ccl}.

\paragraph{AI use disclosure.}
OpenAI Codex (GPT-6 Astra) was first used to perform an analysis of a 
mature draft of this paper, as a first step towards automechanisation of
our results.
This analysis mathematically helped us in two ways.
First, it pointed to the possibility to remove a dependency on the presence of the axiom
\eqref{ax:Cd} in Theorem~\ref{thm:3.14SL}.
Second, it found the axiom \eqref{ax:dend} as a counterexample to canonicity,
together with a proof of this fact, which we refactored and clarified.
Finally, we used OpenAI Codex to automechanise our work,
importantly using the human-generated Rocq mechanisation of~\cite{GroShiClo25}
as a basis.
All AI-generated outputs have been thoroughly inspected and tailored to 
human understanding by the authors, who claim full responsibility for this
paper and its accompanying mechanisation.

\paragraph{Acknowledgements.}
Jim de Groot was supported by Swiss National Science Foundation (SNSF) grant No.~200021\_215157.
Ian Shillito has been supported by the Renaissance Philanthropy grant DEEPER.
This work was supported in part by a grant of access to OpenAI models through the ChatGPT for Academic Researchers program.

We are grateful to Justus Becker and Sonia Marin for fruitful discussions on the topic leading to the genesis of this paper.
We thank Ekaterina Piotrovskaya for her excellent suggestion for the title of this paper.

\section{Constructive modal logics}\label{sec:prelims}
To support our work in later sections, we need to provide some scaffolding: 
a formal language, a modular axiomatic system, a Kripke semantics and 
a generic canonical model construction.

\subsection{Syntax and examples}

The logics we scrutinise in this paper are all expressed in the same language.

\begin{definition}[\rocqdoc{Syntax.im_syntax.html\#form}]
  Let $\Prop$ be a set of propositional variables. 
  We define the language $\Lan$ via the following grammar
  \begin{equation*}
    \varphi ::= p \mid \bot \mid \varphi \land \varphi \mid \varphi
    \lor \varphi \mid \varphi \rightarrow \varphi \mid \Box\varphi \mid \Diamond\varphi,
  \end{equation*}
  where $p\in\Prop$.
  We abbreviate $\neg\phi := \phi\rightarrow\bot$ and $\top := \neg\bot$.
  We recursively define $\Box^n\phi$ as $\Box^0\phi := \phi$
  and $\Box^{n+1}\phi := \Box\Box^n\phi$~(\rocqdoc{Syntax.Scott_Lemmon_syntax.html\#slf_box}).
  For $\Gamma \subseteq \Lan$ and $n\in\mathbb N$, we write $\Box^{-n}(\Gamma) := \{ \phi \in \Lan \mid \Box^n\phi \in \Gamma \}$~(\rocqdoc{GHC.extra_properties.html\#slf_inverse}).
\end{definition}

We describe the constructive modal logics of interest using an axiomatic system that is parametric in a set of
axioms. 
Given such a set $\Lambda$, we write $\AxInst{\Lambda}$ for its set of instances~(\rocqdoc{GHC.extra_properties.html\#epth_schema_axioms}).

\begin{definition}[\rocqdoc{GHC.CKH.html\#Axioms}]
  Let $\mathsf{CKAx}$ be an axiomatisation of intuitionistic logic
  together with the axioms:
  \begin{enumerate}
    \setlength{\itemindent}{2em}
    \myitem{$\mathsf{K_{\Box}}$} \label{ax:Kb}
          $\Box(\phi \to \psi) \to (\Box \phi \to \Box \psi)$
    \myitem{$\mathsf{K_{\Diamond}}$} \label{ax:Kd}
          $\Box(\phi \to \psi) \to (\Diamond \phi \to \Diamond \psi)$
  \end{enumerate}
  For a set $\Lambda$ of axioms,
  define the calculus $\CK \oplus \Lambda$~(\rocqdoc{GHC.CKH.html\#extCKH_prv}) by the following rules:
  \medskip
  \begin{multicols}{2}%
  \begin{enumerate}\itemsep=6pt
    \setlength{\itemindent}{2em}
    \renewcommand{\labelenumi}{(\theenumi) }
    \renewcommand{\theenumi}{$\mathsf{Ax}$}
    \item \label{rule:Ax}
          $\dfrac{\phi\in\AxInst{\mathsf{CKAx}}\cup \AxInst{\Lambda}}{\Gamma \seq \phi}$
    \renewcommand{\theenumi}{$\mathsf{MP}$}
    \item \label{rule:MP}
          $\dfrac{\Gamma \seq \phi \qquad \Gamma \seq \phi \to \psi}{\Gamma \seq \psi}$
    \setlength{\itemindent}{2.1em}
    \renewcommand{\theenumi}{$\mathsf{El}$}
    \item \label{rule:El}
          $\dfrac{\phi \in \Gamma}{\Gamma \seq \phi}$
    \renewcommand{\theenumi}{$\mathsf{Nec}$}
    \item \label{rule:Nec}
          $\dfrac{\emptyset \seq \phi}{\Gamma \seq \Box\phi}$
  \end{enumerate}
  \end{multicols}
  
\medskip\noindent
  A \emph{consecution} is an expression of the form $\Gamma \seq \phi$. 
  We say that $\Gamma\vdash\varphi$ is \emph{provable in} $\CK \oplus \Lambda$,
  and write $\Gamma \vdash_{\Lambda} \phi$, if there exists a tree of
  consecutions built using the rules above with $\Gamma \seq \phi$ as root and
  adequate applications of rules \ref{rule:El} and \ref{rule:Ax} as leaves.
  We also write $\Gamma \not\vdash_{\Lambda} \phi$ if
  $\Gamma \seq \phi$ is not derivable, and for $\Delta \subseteq \Lan$
  we write $\Gamma \vdash_{\Lambda} \Delta$ if
  there exists a finite $\Delta' \subseteq \Delta$ such that
  $\Gamma \vdash_{\Lambda} \bigvee\Delta'$~(\rocqdoc{GHC.Lindenbaum_lem_pair.html\#pair_extCKH_prv}).
  If $\Lambda = \{ \mathsf{A_0}, \ldots, \mathsf{A_n} \}$ is finite, we write
  $\CK \oplus \mathsf{A_0} \oplus \cdots \oplus \mathsf{A_n}$ for $\CK \oplus \Lambda$.
\end{definition}

\subsection{Birelational semantics}

Our work aims at connecting some of the logics above to certain mathematical structures:
birelational frames.

\begin{definition}[\rocqdoc{Kripke.kripke_sem.html\#frame}] \label{def:ck-frame}
  A \emph{CK-frame}, or \emph{frame} for short, 
  is a tuple $\mo{F} = (W, \expl, \leq, R)$ where
  $(W, \leq)$ is a preordered set of \emph{worlds},
  the \emph{exploding world} $\expl \in W$ is 
  such that $\expl \leq w$ implies $\expl = w$ for any world $w \in W$,
  and $R$ is a binary relation on $W$ such that
  $\expl R w$ if and only if $w = \expl$, for all $w \in W$.
\end{definition}

  Let us introduce notation which we use throughout this paper. 
  We write $w \sim v$ if $w \leq v \leq w$,
  i.e.~if two worlds are in the same $\leq$-cluster~(\rocqdoc{Algebra.General_frames.descriptive_frames.html\#cluster}).
  Further, we write $wR^nv$ if $v$ can be reached from $w$ in $n$ steps via $R$~(\rocqdoc{Complepth.SL.Scott_Lemmon_conditions.html\#Scott_Lemmon_path}). In particular, $wR^0v$ iff $w = v$.
  We also write $v\RR w$ for $wRv$.
  We let $R[w] := \{ v \in W \mid wRv \}$ be the set of $R$-successors $w$.
  Finally, we define the upward closure of a subset $a \subseteq W$ by
  ${\uparrow}a := \{ v \in W \mid w \leq v \text{ for some } w \in a \}$~(\rocqdoc{Kripke.correspondence.html\#iupcone}),
  and call $a$ an \emph{upset} if $a={\uparrow}a$.
  The set of upsets of a preorder $(W, \leq)$ or frame $\mo{F}$
  is denoted by $\up(\mo{F})$ or $\up(W, \leq)$.

  While we are interested in which classes of frames correspond to logics, 
  we still need to define models over these frames to interpret formulas of $\lang$.

\begin{definition}[\rocqdoc{Kripke.kripke_sem.html\#model}] \label{def:ck-model}
  A \emph{CK-model}, or \emph{model} for short, is a tuple $\mo{M} = (W, \expl, \leq, R, V)$ where
  $(W, \expl, \leq, R)$ is a frame and $V : \Prop \to \up(W, \leq)$
  is a valuation of the proposition letters such that $\expl\in V(p)$
  for each proposition letter.
  We say that $\mo{M}$ is \emph{based on} the frame $(W, \expl, \leq, R)$.
  The interpretation of $\Lan$-formulas at a world $w$ in a model
  $\mo{M}$ is defined recursively~(\rocqdoc{Kripke.kripke_sem.html\#forces}) by
  \begin{alignat*}{2}
    &\mo{M}, w \Vdash p &&\iff w \in V(p) \\
    &\mo{M}, w \Vdash \bot &&\iff w = \expl \\
    &\mo{M}, w \Vdash \phi \wedge \psi
    &&\iff \mo{M}, w \Vdash \phi \text{ and } \mo{M}, w \Vdash \psi \\
    &\mo{M}, w \Vdash \phi \vee \psi
    &&\iff \mo{M}, w \Vdash \phi \text{ or } \mo{M}, w \Vdash \psi \\
    &\mo{M}, w \Vdash \phi \to \psi
    &&\iff \text{for all } v \in W,
           \text{ if } w \leq v
           \text{ and } \mo{M}, v \Vdash \phi
           \text{ then } \mo{M}, v \Vdash \psi \\
    &\mo{M}, w \Vdash \Box\phi
    &&\iff \text{for all } v, u \in W,
           \text{ if } w \leq v
           \text{ and } v R u
           \text{ then } \mo{M}, u \Vdash \phi \\
    &\mo{M}, w \Vdash \Diamond\phi
    &&\iff \text{for all } v \in W
           \text{ with } w \leq v,
           \text{ there exists } u \in W \\
    &&& \hspace{14.4em}
           \text{ such that } vRu
           \text{ and } \mo{M}, u \Vdash \phi
  \end{alignat*}
  We write $\llb \phi \rrb^{\mo{M}} := \{ w \in W \mid \mo{M}, w \Vdash \phi \}$
  for the \emph{truth set} of $\phi$ in $\mo{M}$,
  and say that $\phi$\emph{ is valid in }$\mo{M}$ if $\llb \phi \rrb^{\mo{M}}=W$~(\rocqdoc{Kripke.kripke_sem.html\#mvalid}).
  Further, we say that $\phi$ \emph{is valid in a frame} $\mo{F}$ if $\phi$ is valid
  in all models based on $\mo{F}$~(\rocqdoc{Kripke.kripke_sem.html\#fvalid}).
  We say that $\Gamma$ \emph{semantically entails} $\phi$,
  and write $\Gamma\models\phi$, if for any model $\mo{M}$ we have 
  $\bigcap_{\psi \in \Gamma} \llb \psi \rrb^{\mo{M}} \subseteq \llb \phi \rrb^{\mo{M}}$.
  To specify that $\Gamma\models\phi$ holds in a class of frames $\mathcal C$,
  we write $\Gamma\models_{\mathcal C}\phi$~(\rocqdoc{Kripke.kripke_sem.html\#loc_conseq}). 
  Finally, when the class $\mathcal C$ is the class of frames validating the axioms 
  $\Lambda$~(\rocqdoc{Complepth.epth_canonicity.html\#epth_axiom_frames}), we write $\Gamma\models_{\Lambda}\phi$.
\end{definition}

  Models in this semantics satisfy the usual persistence property.

\begin{lemma}[\rocqdoc{Kripke.kripke_sem.html\#Persistence}]\label{lem:persistence}
  Let $\mo{M} = (W, \expl, \leq, R, V)$ be a model.
  Then the truth set $\llb \phi \rrb^{\mo{M}}$ is an upset of $(W, \leq)$
  for every $\phi \in \Lan$.
\end{lemma}

  While frames form an adequate basis for constructive modal logics, 
  they can be refined via a frame condition without impacting the 
  logical strength of the semantics, as we will see later.
  This refinement was already noted by
  Dalmonte~\cite[Section~7.5]{dalmonte_minimal_2025}.

  To graphically represent frame conditions, we introduce some conventions for
  depicting frames as graphs: we use $\tikzarrow$ to represent 
  $\leq$-edges, and $\tikzcircarrow$ for $R$-edges. 
  Furthermore, when depicting conditions on frames, we use dashed arrows to indicate 
  existential quantification (there exists a successor) and plain arrows for universal
  quantification (for all successors).

\begin{definition}[\rocqdoc{Kripke.kripke_sem.html\#backward_confluent}]
  A frame $\mo{F} = (W, \expl, \leq, R)$ satisfies the
  \emph{backward confluence condition} if for all $w, v, u \in W$ such that
  $w R v \leq u$, there exists some $s \in W$ such that $w \leq s R u$.
  In a diagram:
  \begin{equation*}
    \begin{tikzpicture}[scale=.8]
        \node (w) at (0,0)   {$w$};
        \node (v) at (2,0)   {$v$};
        \node (s) at (0,1.5) {$s$};
        \node (u) at (2,1.5) {$u$};
        \draw[-Circle] (w) to (v);
        \draw[-latex] (v) to (u);
        \draw[-latex, dashed] (w) to (s);
        \draw[-Circle, dashed] (s) to (u);
    \end{tikzpicture}
  \end{equation*}
  A model is called backward confluent if its underlying frame
  is backward confluent.
\end{definition}

  Backward confluent models conveniently simplify the interpretation of nested modalities.

\begin{lemma}[\rocqdoc{Complepth.SL.Scott_Lemmon_conditions.html\#backward_confluent_box_paths}]\label{lem:boxn}
  Let $\mo{M} = (W, \expl, \leq, R, V)$ be a backward confluent model.
  Then we have
  \begin{alignat*}{2}
    &\mo{M}, w \Vdash \Box^n \phi
    &&\iff \text{for all } v, u \in W,
           \text{ if } w \leq v
           \text{ and } v R^n u
           \text{ then } \mo{M}, u \Vdash \phi \\
    &\mo{M}, w \Vdash \Box^n\Diamond \phi
    &&\iff \text{for all } v, u \in W,
           \text{ if } w \leq v
           \text{ and } v R^n u \\
    &&&\phantom{\iff}
           \text{then there exists } s \in W
           \text{ such that } u R s
           \text{ and } \mo{M}, s \Vdash \phi
  \end{alignat*}
\end{lemma}
\begin{proof}
  The left-to-right direction of these statements holds by definition. 
  For the converse, we exploit backward confluence.
  Instead of providing a detailed proof by induction on $n$, we 
  provide the case $n=3$ of the first statement, 
  which gives an understanding of the iterated
  steps at play in the proof.
  
  Assume that for all $v,u\in W$ such that $w\leq v$ and $vR^3u$, we have $\mo{M},u\Vdash\phi$.
  To show $\mo{M}, w \Vdash \Box^3 \phi$ we need to demonstrate that any 
  world $u$ reachable from $w$ via the composition $\leq; R$ \emph{repeated 3 times}
  satisfies $\phi$. 
  Graphically, this pattern forms the staircase on the left below.
  Thanks to backward confluence, we can complete this staircase in phases,
  with the first phase depicted in the middle, and the second on the right.

  \begin{equation*}
    \begin{tikzpicture}[xscale=1,yscale=1]
        \node (w)   at (0,0) {$w$};
        \node (v0)  at (0,1) {};
        \node (v1)   at (1,1) {};
        \node (v2)  at (1,2) {};
        \node (v3)   at (2,2) {};
        \node (v4)  at (2,3) {};
        \node (u)   at (3,3) {$u$};
        \draw[-latex] (w) to (v0);
        \draw[-Circle] (v0) to (v1);
        \draw[-latex] (v1) to (v2);
        \draw[-Circle] (v2) to (v3);
        \draw[-latex] (v3) to (v4);
        \draw[-Circle] (v4) to (u);
        \node (w)   at (5,0) {$w$};
        \node (v0)  at (5,1) {};
        \node (v1)   at (6,1) {};
        \node (v2)  at (6,2) {};
        \node (v3)   at (7,2) {};
        \node (v4)  at (7,3) {};
        \node (u)   at (8,3) {$u$};

        \node (v5)   at (5,2) {};
        \node (v6)  at (6,3) {};
        \draw[-latex] (w) to (v0);
        \draw[-Circle] (v0) to (v1);
        \draw[-latex] (v1) to (v2);
        \draw[-Circle] (v2) to (v3);
        \draw[-latex] (v3) to (v4);
        \draw[-Circle] (v4) to (u);

        \draw[-Circle] (v5) to (v2);
        \draw[-latex] (v0) to (v5);
        \draw[-Circle] (v6) to (v4);
        \draw[-latex] (v2) to (v6);
        \node (w)   at (10,0) {$w$};
        \node (v0)  at (10,1) {};
        \node (v1)   at (11,1) {};
        \node (v2)  at (11,2) {};
        \node (v3)   at (12,2) {};
        \node (v4)  at (12,3) {};
        \node (u)   at (13,3) {$u$};

        \node (v5)   at (10,2) {};
        \node (v6)  at (11,3) {};
        \node (v7)  at (10,3) {$v$};
        \draw[-latex] (w) to (v0);
        \draw[-Circle] (v0) to (v1);
        \draw[-latex] (v1) to (v2);
        \draw[-Circle] (v2) to (v3);
        \draw[-latex] (v3) to (v4);
        \draw[-Circle] (v4) to (u);

        \draw[-Circle] (v5) to (v2);
        \draw[-latex] (v0) to (v5);
        \draw[-Circle] (v6) to (v4);
        \draw[-latex] (v2) to (v6);
        \draw[-Circle] (v7) to (v6);
        \draw[-latex] (v5) to (v7);
    \end{tikzpicture}
  \end{equation*}
  Exploiting the existence of $v$, which is such that $w\leq v$ and $vR^3u$, together with our assumption, we obtain $\mo{M},u\Vdash\phi$.

  In general, the satisfaction of $\Box^n\phi$ relies on such a staircase with $n$ steps, 
  which can be iteratively completed in such a way that the $n$ modal steps in the staircase
  get reflected in a modal chain of length $n$ at the top starting in a world $\leq$-reachable from $w$.
\end{proof}

  We note that in absence of backward confluence the above lemma does not necessarily hold.
  An easy example, e.g.~a staircase with two $\leq;R$ steps, demonstrates this.

  We define logics using axiom schemas.
  Replacing the meta-variables in such an axiom schema yields a
  formula in $\Lan$, called an \emph{instance} of the axiom.
  Validity of axiom schemas on frames is defined as expected:

\begin{definition}[\rocqdoc{GHC.extra_properties.html\#epth_schema_axioms},\rocqdoc{Complepth.epth_canonicity.html\#epth_axiom_frames}]
  An axiom schema $\phi$ is \emph{valid} on a frame
  $\mo{F}$ if every instance is valid on $\mo{F}$.
\end{definition}

  However, the validity of an axiom $\phi$ can be reduced to a single instance, which we call a
  \emph{proposition instance} and denote $\phi^p$, where distinct meta-variables are 
  instantiated by distinct propositional variables.
  For example, a proposition instance of the axiom $\psi\to\psi$ is $p\to p$.

\begin{lemma}[\rocqdoc{Complepth.epth_canonicity.html\#epth_frame_valid_substitution}]\label{lem:every-subs-inst}
  Let $\mo{F}$ be a frame and $\phi$ an axiom schema.
  Then $\phi$ is valid on $\mo{F}$ if and only if $\mo{F} \Vdash \phi^p$.
\end{lemma}
\begin{proof}
  If $\phi$ is valid on $\mo{F}$ then we clearly have $\mo{F} \Vdash \phi^p$.
  For the converse, suppose $\mo{F} \Vdash \phi^p$ and let
  $\phi'$ be any instance of $\phi$
  and $V$ be an arbitrary valuation for $\mo{F}$.
  Then there exists a substitution $\sigma$ such that $(\phi^p)^{\sigma} = \phi'$.
  Let $V'$ be the valuation given by $V'(p) = \llb p^{\sigma} \rrb^{(\mo{F}, V)}$.
  Then a routine induction on the structure of $\psi$ shows that
  \begin{equation*}
    (\mo{F}, V), w \Vdash \psi^{\sigma} \iff (\mo{F}, V'), w \Vdash \psi.
  \end{equation*}
  Since $\mo{F} \Vdash \phi^p$ we have $(\mo{F}, V') \Vdash \phi^p$,
  hence since $(\phi^p)^{\sigma} = \phi'$ we obtain $(\mo{F}, V) \Vdash \phi'$.
\end{proof}

\subsection{A canonical model construction}\label{subsec:can-mod}

  To show that logics correspond to specific classes of frames, we are required
  to establish completeness theorems. 
  To attain this goal in generality, we leverage a parametric canonical model construction.
  
  Canonical models for intuitionistic (modal) logics are often based on
  the set of \emph{theories} of a logic ordered by inclusion.
  However, this approach does not work for $\CK$ as it yields a
  frame in which diamonds distribute over joins.
  Therefore canonical models for $\CK$ and its extensions often use
  pairs consisting of a prime theory and some additional information
  as worlds of the canonical model.
  For instance, the canonical models in~\cite{Wij90} and~\cite{GroShiClo25}
  are based on so-called \emph{segments}, which are pairs of the form
  $(\Gamma, \mc{U})$ where $\Gamma$ is a prime theory and $\mc{U}$ is a set
  of prime theories. In a similar vein, \cite{AleEA01} uses pairs
  $(\Gamma, \Theta)$ consisting of a prime theory $\Gamma$ and 
  an arbitrary set of formulas~$\Theta$.
  
  In this paper, we use pairs similar to those in~\cite{AleEA01},
  but we modify the modal relation connecting them. 
  This gives rise to the canonical model defined next.

\begin{definition}\label{def:segment} Let $\Lambda$ be a set of axioms.
  \begin{enumerate}
    \item A \emph{$\Lambda$-prime theory} is a subset $\Gamma \subseteq \Lan$ such that:
          \begin{itemize}
            \item if $\Gamma \vdash_{\Lambda} \phi$ then $\phi \in \Gamma$~(\rocqdoc{GHC.Lindenbaum_lem.html\#closed});
            \item if $\phi \vee \psi \in \Gamma$ then $\phi \in \Gamma$ or $\psi \in \Gamma$~(\rocqdoc{GHC.Lindenbaum_lem.html\#prime}).
          \end{itemize}
    \item A set $I$ of formulas is called \emph{upward directed}~(\rocqdoc{GHC.extra_properties.html\#directed}) if for all
          $\phi, \psi \in I$ there exists $\chi \in I$ such that
          $\phi \vdash_{\Lambda} \chi$ and $\psi \vdash_{\Lambda} \chi$.
    \item An \emph{enhanced $\Lambda$-prime theory}~(\rocqdoc{Complepth.general_epth_completeness.html\#ep_theory}) is a pair $(\Gamma, I)$ consisting
          of a prime theory $\Gamma$ and an upward directed set $I$ of formulas
          such that:
          \begin{itemize}
            \item $\phi \in I$ implies $\Diamond\phi \notin \Gamma$;
            \item if $I = \emptyset$ then $\Diamond\bot \in \Gamma$.
          \end{itemize}
          When $\Lambda$ is clear from context, we refer to
          enhanced $\Lambda$-prime theories simply as
          \emph{EP-theories}.
  \end{enumerate}
\end{definition}

  Note that we do not require our prime theories to be consistent;
  when they are,
  we call them \emph{proper}.
  Therefore, we obtain a (single) inconsistent $\Lambda$-prime theory
  that is equal to $\Lan$~(\rocqdoc{GHC.extra_properties.html\#closed_bot_all}).
  If $(\Gamma, I)$ is an EP-theory and $\Gamma$ is the inconsistent
  prime theory, then $I$ is necessarily empty~(\rocqdoc{Complepth.general_epth_completeness.html\#pt_bot_expl}).
  Before defining a canonical model based on EP-theories, we recall the Lindenbaum lemma~\cite[Lemma 5.1]{chagrov_modal_1997}:

\begin{lemma}[\rocqdoc{GHC.Lindenbaum_lem_pair.html\#Lindenbaum_pair}]
  Let $\Lambda$ be a set of axioms and $\Gamma \cup \Delta \subseteq \Lan$.
  If $\Gamma \not\vdash_{\Lambda} \Delta$ then there exists a $\Lambda$-prime theory
  $\Gamma' \supseteq \Gamma$ such that $\Gamma' \not\vdash_{\Lambda} \Delta$.
\end{lemma}

\begin{definition}[\rocqdoc{Complepth.general_epth_completeness.html\#CM}]\label{def:can-mod}
  Let $W_{\Lambda}$ be the set of EP-theories (with respect to $\Lambda$),
  and define binary orders on $W_{\Lambda}$ by
  \begin{align*}
    (\Gamma, I) \subsetsim (\Delta, J)
      &\iff \Gamma \subseteq \Delta \\
    (\Gamma, I) R_{\Lambda} (\Delta, J)
      &\iff \Box^{-1}(\Gamma) \subseteq \Delta
            \text{ and } \Delta \cap I = \emptyset
  \end{align*}
  The unique EP-theory whose prime theory equals the entire language
  is $\expl_{\Lambda}:= (\Lan, \emptyset)$.
  Then the \emph{canonical frame} is given by
  \begin{equation*}
    \mo{F}_{\Lambda} := (W_{\Lambda}, \expl_{\Lambda}, \subsetsim, R_{\Lambda}).
  \end{equation*}
  Adding the \emph{canonical valuation} $V_{\Lambda}$, given by
  $V_{\Lambda}(p) = \{ (\Gamma, I) \in W_{\Lambda} \mid p \in \Gamma \}$,
  yields the canonical model
  \begin{equation*}
    \mo{M}_{\Lambda} := (W_{\Lambda}, \expl_{\Lambda}, \subsetsim, R_{\Lambda}, V_{\Lambda}).
  \end{equation*}
\end{definition}

  It turns out that the canonical model always satisfies the backward confluence condition.

\begin{lemma}[\rocqdoc{Complepth.general_epth_completeness.html\#CF_backward_confluent}]\label{lem:can-back-con}
  The canonical model is backward confluent.
\end{lemma}
\begin{proof}
  Suppose $(\Gamma, I) R_{\Lambda} (\Delta, J) \subsetsim (\Pi, P)$.
  We need to find an EP-theory $(\Sigma, S)$ that completes the picture below:
  \begin{equation*}
    \begin{tikzpicture}[scale=1.4,xscale=1.5]
        \node (w) at (0,0) {$(\Gamma, I)$};
        \node (v) at (1,0) {$(\Delta, J)$};
        \node (u) at (1,1) {$(\Pi, P)$};
        \node (t) at (0,1) {$(\Sigma, S)$};
        \draw[-Circle] (w) to (v);
        \draw[-latex]  (v) to (u);
        \draw[-latex, dashed] (w) to (t);
        \draw[-Circle, dashed] (t) to (u);
    \end{tikzpicture}
  \end{equation*}
  We first perform a case distinction on the presence of $\Diamond\bot$ in $\Gamma$.
  If $\Diamond\bot \in \Gamma$ then we can use $(\Sigma, S) = (\Gamma, \emptyset)$.
  Indeed, we have $\Box^{-1}(\Gamma) \subseteq \Delta \subseteq \Pi$ and $\Pi\cap\emptyset=\emptyset$.
  If $\Diamond\bot\not\in\Gamma$, we do another case distinction on the equality between
  $(\Pi,P)$ and $\expl_\Lambda$.
  If $(\Pi, P) = \expl_{\Lambda}$ then we take $(\Sigma, S) = \expl_\Lambda$: 
  clearly $\Gamma\subseteq\lang$ and we have $\expl_\Lambda R_\Lambda \expl_\Lambda$.
  If $(\Pi, P) \neq \expl_{\Lambda}$, then we can use $(\Sigma, S) = (\Gamma, \{ \bot \})$.
  In this last case we have that $(\Gamma, \{ \bot \})$ is an EP-theory, 
  because $\Diamond\bot\not\in\Gamma$.
  Moreover, $(\Gamma, \{ \bot \}) R_{\Lambda} (\Pi, P)$
  because $\Box^{-1}(\Gamma) \subseteq \Delta \subseteq \Pi$
  and $\Pi\cap\{\bot\}=\emptyset$ as $(\Pi, P) \neq \expl_{\Lambda}$.
\end{proof}

  The next lemmas allow us to construct EP-theories from prime theories and other EP-theories, in certain cases.

\begin{lemma}[\rocqdoc{Complepth.general_epth_completeness.html\#ep_theory_of_prime_theory}]\label{lem:prim-seg-exist}
  For any prime theory $\Gamma$ there exists an EP-theory $(\Gamma,I)$.
\end{lemma}
\begin{proof}
  If $\Diamond\bot\in\Gamma$, we pick $I := \emptyset$.
  If not, we pick $I := \{\bot\}$ instead.
\end{proof}

\begin{lemma}[\rocqdoc{Complepth.general_epth_completeness.html\#ep_theory_existence}]\label{lem:seg-exist}
  Let $(\Gamma, I)$ be an EP-theory such that $\Diamond\top \in \Gamma$.
  Then there exists an EP-theory $(\Delta, J)$ such that
  $(\Gamma, I) R_{\Lambda} (\Delta, J)$.
\end{lemma}
\begin{proof}
  If $I=\emptyset$, then we can use $\expl_{\Lambda}$ as the successor.
  If $I\neq\emptyset$, then we need to find some prime theory $\Delta$ such that
  $\Box^{-1}(\Gamma) \subseteq \Delta$ and $\Delta \cap I = \emptyset$.
  To this end, it suffices to prove $\Box^{-1}(\Gamma) \not\vdash_{\Lambda} I$,
  because then we can employ the Lindenbaum lemma to get a suitable $\Delta$.
  This can then be extended to an EP-theory $(\Delta, J)$ via Lemma~\ref{lem:prim-seg-exist}.
  Suppose towards a contradiction that
  \begin{equation*}
    \Box^{-1}(\Gamma) \vdash_{\Lambda} I.
  \end{equation*}
  Then there exist $\gamma \in \Box^{-1}(\Gamma)$ and $\psi \in I$ such that
  $\gamma \vdash \psi$. This implies $\gamma \vdash_{\Lambda} \top \to \psi$
  and hence $\Box\gamma \vdash_{\Lambda} \Diamond\top \to \Diamond\psi$.
  Since $\Box\gamma, \Diamond\top \in \Gamma$,
  it follows that $\Diamond\psi \in \Gamma$,
  contradicting the assumption that $\psi \in I$.
\end{proof}

    We turn to a cornerstone of the completeness proof: the truth lemma.

\begin{lemma}[Truth lemma~\rocqdoc{Complepth.general_epth_completeness.html\#truth_lemma}]\label{lem:truth}
  For any EP-theory $(\Gamma, I)$ and $\phi \in \Lan$ we have
  \begin{equation*}
    \mo{M}_{\Lambda}, (\Gamma, I) \Vdash \phi \iff \phi \in \Gamma.
  \end{equation*}
\end{lemma}
\begin{proof}
  We proceed by induction on the structure of $\phi$.
  The case for $\phi = p \in \Prop$ holds by definition of the canonical
  valuation, and the case for $\phi = \bot$ follows from the fact that
  $\expl_{\Lambda}$ is the unique EP-theory whose prime theory contains $\bot$.
  The inductive steps for $\wedge$ and $\vee$ are routine.
  The inductive step for $\phi = \psi \to \chi$ also proceeds as usual,
  using the fact that any prime theory $\Delta$ can be extended to an
  EP-theory via Lemma \ref{lem:prim-seg-exist}.

  \medskip\noindent
  \textit{Case $\phi = \Box\psi$.} \;
    If $\Box\psi \in \Gamma$ and $(\Gamma, I) \subsetsim (\Delta, J) R_{\Lambda} (\Pi, P)$
    then by definition $\Box\psi \in \Delta$ and hence $\psi \in \Pi$.
    The induction hypothesis then yields $(\Pi, P) \Vdash \psi$,
    and hence $(\Gamma, I) \Vdash \Box\psi$.
    
    For the converse, suppose $\Box\psi \notin \Gamma$.
    We claim that $\Box^{-1}(\Gamma) \not\vdash_{\Lambda} \psi$.
    If this were not the case, i.e.~if  $\Box^{-1}(\Gamma) \vdash_{\Lambda} \psi$,
    then there would exist $\Box\gamma_1, \ldots, \Box\gamma_n \in \Gamma$
    such that $\gamma_1, \ldots, \gamma_n \vdash_{\Lambda} \psi$,
    which by monotonicity of $\Box$ implies
    $\Box\gamma_1, \ldots, \Box\gamma_n \vdash_{\Lambda} \Box\psi$,
    so that $\Box\psi \in \Gamma$, a contradiction.
    Using the Lindenbaum lemma we can extend $\Box^{-1}(\Gamma)$ to some prime theory
    $\Pi$ that does not contain $\psi$.
    Lemma \ref{lem:prim-seg-exist} lifts $\Pi$ to an EP-theory $(\Pi,J)$ such that
    $(\Pi, J) \not\Vdash \psi$ by the induction hypothesis.
    Now, to connect $(\Gamma, I)$ to $(\Pi,J)$ in the adequate way and prove our goal, we make a 
    case distinction.
    If $\Diamond\bot\in\Gamma$, then we have $(\Gamma, I) \subsetsim (\Gamma, \emptyset) R_{\Lambda} (\Pi, J)$, which entails $(\Gamma, I) \not\Vdash \Box\psi$.
    If $\Diamond\bot\not\in\Gamma$, then we have $(\Gamma, I) \subsetsim (\Gamma, \{\bot\}) R_{\Lambda} (\Pi, J)$, as $\bot\not\in\Pi$ given that $\psi\not\in\Pi$.
    Again, this entails $(\Gamma, I) \not\Vdash \Box\psi$.

  \medskip\noindent
  \textit{Case $\phi = \Diamond\psi$.} \;
    Suppose $\Diamond\psi \in \Gamma$
    and let $(\Delta, J)$ be any EP-theory such that $(\Gamma, I) \subsetsim (\Delta, J)$.
    If $J=\emptyset$, then we clearly have that $(\Delta, J)R_{\Lambda}\expl_{\Lambda}$.
    Via the induction hypothesis, we therefore find an $R_{\Lambda}$-successor of $(\Delta, J)$
    satisfying $\psi$.
    If $J\neq\emptyset$, we claim that $\Box^{-1}(\Delta), \psi \not\vdash_{\Lambda} J$.
    If this were false, then there would exist
    $\Box\delta_1, \ldots, \Box\delta_n \in \Delta$
    and $\chi_1, \ldots, \chi_m \in J$ such that
    $\delta_1, \ldots, \delta_n, \psi \vdash_{\Lambda} \chi_1 \vee \cdots \vee \chi_m$.
    Since $J$ is upward directed, there must be some $\chi \in J$ such that
    $\delta_1, \ldots, \delta_n, \psi \vdash_{\Lambda} \chi$.
    This implies $\Box\delta_1, \ldots, \Box\delta_n, \Diamond\psi \vdash_{\Lambda} \Diamond\chi$,
    and hence $\Delta \vdash_{\Lambda} \Diamond\chi$, contradicting the assumption
    that $\chi \in J$.
    Applying Lindenbaum's lemma then yields a prime theory $\Pi$ that contains
    $\Box^{-1}(\Delta)$ and $\psi$, and is disjoint from $J$.
    We can extend this to an EP-theory $(\Pi,P)$ via Lemma~\ref{lem:prim-seg-exist}
    and by the induction hypothesis $(\Pi, P) \Vdash \psi$.
    Whether $J$ is equal to $\emptyset$ or not, we showed that
    $(\Delta, J)$ has an $R_{\Lambda}$-successor satisfying $\psi$;
    this proves that $(\Gamma, I) \Vdash \Diamond\psi$.

    For the converse, suppose $\Diamond\psi \notin \Gamma$.
    Then $(\Gamma, \{ \psi \})$ is a EP-theory
    such that $(\Gamma, I) \subsetsim (\Gamma, \{ \psi \})$.
    Moreover, for any EP-theory $(\Delta, J)$ such that
    $(\Gamma, \{ \psi \}) R_{\Lambda} (\Delta, J)$ we have
    $\psi \notin \Delta$ by definition of $R_{\Lambda}$.
    Therefore, by induction, no $R_{\Lambda}$-successor of $(\Gamma, \{ \psi \})$
    satisfies $\psi$, and hence $(\Gamma, I) \not\Vdash \Diamond\psi$.
\end{proof}

  In order to derive completeness results for extensions of $\CK$ with
  a set $\Lambda$ of additional axioms, we need the canonical frame
  $\mo{F}_{\Lambda}$ to validate all axioms in $\Lambda$.

\begin{definition}[\rocqdoc{Complepth.epth_canonicity.html\#canonical}]\label{def:canonical}
  A formula $\phi \in \Lan$ is called \emph{canonical} if, for every $\Lambda \subseteq \Lan$
  containing $\phi$, the canonical frame $\mo{F}_{\Lambda}$ validates $\phi$.
\end{definition}

  By design, canonical formulas yield completeness results:

\begin{theorem}[\rocqdoc{Complepth.epth_canonicity.html\#canonicity_Sound_Complete}]
  If $\Lambda$ is a set of canonical formulas, then
  $\CK \oplus \Lambda$ is sound and strongly complete with respect to the
  class of frames validating $\Lambda$.
\end{theorem}
\begin{proof}
  Soundness holds by definition.
  For strong completeness, suppose $\Gamma \not\vdash_{\Lambda} \phi$.
  Then we can use the Lindenbaum lemma to extend $\Gamma$ to a prime theory
  $\Gamma'$ that does not contain $\phi$.
  Extending this to an EP-theory via Lemma~\ref{lem:prim-seg-exist} yields a world
  of the canonical model for $\Lambda$ that satisfies all formulas in $\Gamma$ and falsifies $\phi$.
  Combining this with the fact that the canonical frame validates $\Lambda$,
  we find that $\Gamma \not\models_{\Lambda} \phi$.
\end{proof}

\section{Logics between CK and IK}\label{sec:CKIK}
  In this section, we establish that
  the three axioms from the axiomatisation of
  $\IK$ that are not in $\CK$ are all canonical.
  This way, we obtain completeness of each of the eight logics between
  $\CK$ and $\IK$ parametrised by the axioms
  $\axref{ax:Nd}$, $\axref{ax:Cd}$ and $\axref{ax:Idb}$.
  This provides an improvement on \cite[Corollary~VI.1]{GroShiClo25},
  because in each case we obtain completeness with respect to the class of
  frames satisfying the relevant \emph{sufficient} frame conditions.
  Moreover, we do so using a single canonical model construction,
  as opposed to the three distinct canonical models used in~\cite{GroShiClo25}.

  We use the following frame conditions, which are adapted from
  those introduced in~\cite{GroShiClo25}.
  Recall that we write $x \sim y$ if ($x \leq y$ and $y \leq x$).

\begin{definition}\label{def:CK-IK-corr}
  Define the following frame conditions for backward confluent
  frames $(W, \expl, \leq, R)$:
  \begin{enumerate}\itemindent=4em
    \myitem{\ref{ax:Nd}-suff}\label{ax:Nd-suff} \;
            $\forall x (( x R \expl) \to (x = \expl))$\hspace{0.2cm}(\rocqdoc{Kripke.correspondence.html\#suff_Nd_frame})
    \myitem{\ref{ax:Cd}-suff}\label{ax:Cd-suff} \;
            $\forall x \exists x' ( (x \sim x') \land \forall y \forall z( (x' \leq y \land x' R z) \to \exists t (y R t \land z \leq t)))$\hspace{0.2cm}(\rocqdoc{Kripke.correspondence.html\#cluster_Cd_frame})
    \myitem{\ref{ax:Idb}-suff}\label{ax:Idb-suff} \;
            $\forall x \forall y((xRy) \to \exists z (x \leq z \land z R y \wedge \forall t(z \leq t \to \exists s( t R s \wedge y \leq s))))$\hspace{0.2cm}(\rocqdoc{Kripke.correspondence.html\#stable_Idb_frame})
  \end{enumerate}
\end{definition}

  The last two frame conditions can be depicted as follows:
  \begin{equation*}
    \begin{tikzpicture}[xscale=1.8, yscale=1.2]
        \node (w)  at (0,0) {$w$};
        \node (wp) at (0,1) {$w'$};
        \node (v)  at (0,2) {$v$};
        \node (u)  at (1,1) {$u$};
        \node (t)  at (1,2) {$t$};
        \draw[latex-latex, dashed] (w) to (wp);
        \draw[-Circle] (wp) to (u);
        \draw[-latex]  (wp) to (v);
        \draw[-latex, dashed] (u) to (t);
        \draw[-Circle, dashed] (v) to (t);
        \node (w)  at (3,0) {$w$};
        \node (wp) at (3,1) {$w'$};
        \node (v)  at (3,2) {$v$};
        \node (u)  at (4,0) {$u$};
        \node (t)  at (4,2) {$t$};
        \draw[-latex, dashed] (w) to (wp);
        \draw[-Circle] (w) to (u);
        \draw[-Circle, dashed] (wp) to (u);
        \draw[-latex]  (wp) to (v);
        \draw[-latex, dashed] (u) to (t);
        \draw[-Circle, dashed] (v) to (t);
    \end{tikzpicture}
  \end{equation*}

\begin{proposition}
  Let $\mo{F} = (W, \expl, \leq, R)$ be a backward confluent frame.
  \begin{enumerate}
    \item If $\mo{F}$ satisfies~\eqref{ax:Nd-suff} then $\mo{F} \Vdash \axref{ax:Nd}$\hspace{0.2cm}{$($\rocqdoc{Sahlqvist_epth.CK_to_IK_Sahlqvist_extensions.html\#WK_sufficient_axioms_valid}$)$}.
    \item If $\mo{F}$ satisfies~\eqref{ax:Cd-suff} then $\mo{F} \Vdash \axref{ax:Cd}$\hspace{0.2cm}{$($\rocqdoc{Sahlqvist_epth.CK_to_IK_Sahlqvist_extensions.html\#CKCd_sufficient_axioms_valid}$)$}.
    \item If $\mo{F}$ satisfies~\eqref{ax:Idb-suff} then $\mo{F} \Vdash \axref{ax:Idb}$\hspace{0.2cm}{$($\rocqdoc{Sahlqvist_epth.CK_to_IK_Sahlqvist_extensions.html\#CKIdb_sufficient_axioms_valid}$)$}.
  \end{enumerate}
\end{proposition}
\begin{proof}
  This follows from combining results from~\cite[Section~V]{GroShiClo25}
  and backward confluence.
\end{proof}

  We can use these frame conditions to prove that each of the three axioms
  is canonical.

\begin{lemma}[\rocqdoc{Complepth.CK_IK.common_epth_conditions.html\#CF_suff_Nd}]
  Suppose $\axref{ax:Nd} \in \Lambda$.
  Then the canonical frame $\mo{F}_{\Lambda}$ satisfies~\eqref{ax:Nd-suff}.
\end{lemma}
\begin{proof}
    Let $\axref{ax:Nd} \in \Lambda$ and let $(\Gamma, I)$ be an EP-theory with $(\Gamma, I) \canrel \canbomb$.
    Then we must have $I = \emptyset$, hence $\DIA \BOT \in \Gamma$.
    As $\vdash_{\Lambda} \Diamond\bot \to \bot$, it follows that $\Gamma = \lang$ by deductive closure, showing $(\Gamma, I) = \canbomb$.
\end{proof}

\begin{lemma}[\rocqdoc{Complepth.CK_IK.common_epth_conditions.html\#CF_cluster_Cd}]\label{lem:Cd}
  Suppose $\axref{ax:Cd} \in \Lambda$.
  Then $\mo{F}_{\Lambda}$ satisfies~\eqref{ax:Cd-suff}.
\end{lemma}
\begin{proof}
  Let $\axref{ax:Cd} \in \Lambda$. We prove that $\mo{F}_{\Lambda}$
  satisfies~\eqref{ax:Cd-suff}. To this end, let $(\Gamma, I) \in W_{\Lambda}$.
  Define $D := \{ \phi \in \Lan \mid \Diamond\phi \notin \Gamma \}$.
  Then it follows from $\axref{ax:Cd}$ that $D$ is upward directed
  and by definition $\phi \in D$ implies $\Diamond\phi \notin \Gamma$,
  so $(\Gamma, D)$ is an EP-theory. Clearly we have $(\Gamma, I) \sim (\Gamma, D)$.

  We claim that for all $(\Delta, J), (\Sigma, S) \in W_{\Lambda}$
  such that $(\Gamma, D) \subsetsim (\Delta, J)$ and $(\Gamma, D) R_{\Lambda} (\Sigma, S)$,
  we can find an EP-theory $(\Pi, P)$ such that $(\Delta, J) R_{\Lambda} (\Pi, P)$
  and $(\Sigma, S) \subsetsim (\Pi, P)$. Pictorially:
  \begin{equation*}
    \begin{tikzpicture}[xscale=2.2, yscale=1.5]
        \node (GI) at (0,.05) {$(\Gamma, I)$};
        \node (GD) at (0,1) {$(\Gamma, D)$};
        \node (DJ) at (0,2) {$(\Delta, J)$};
        \node (S)  at (1,1) {$(\Sigma, S)$};
        \node (P)  at (1,2) {$(\Pi, P)$};
        \draw[latex-latex] (GI) to (GD);
        \draw[-Circle] (GD) to (S);
        \draw[-latex]  (GD) to (DJ);
        \draw[-latex, dashed] (S) to (P);
        \draw[-Circle, dashed] (DJ) to (P);
    \end{tikzpicture}
  \end{equation*}
  So suppose given such $(\Delta, J)$ and $(\Sigma, S)$.
  Then we have
  \begin{equation}\label{eq:Cd}
    \Box^{-1}(\Delta), \Sigma \not\vdash_{\Lambda} J.
  \end{equation}
  To see this, suppose towards a contradiction that
  $\Box^{-1}(\Delta), \Sigma \vdash_{\Lambda} J$.
  Then using compactness and the fact that $\Box^{-1}(\Delta)$ and $\Sigma$
  are closed under finite conjunctions and $J$ is upward directed,
  we can find $\Box\delta \in \Delta$, $\sigma \in \Sigma$ and
  $\psi \in J$ such that $\delta, \sigma \vdash_{\Lambda} \psi$.
  This implies $\Box\delta, \Diamond\sigma \vdash_{\Lambda} \Diamond\psi$.
  Since $\sigma \in \Sigma$ we must have $\Diamond\sigma \in \Gamma$
  (for $\Diamond\sigma \notin \Gamma$ would imply $\sigma \in D$,
  so that $\sigma \notin \Sigma$), hence $\Diamond\sigma \in \Delta$.
  But by assumption we have $\Box\delta \in \Delta$, so we find
  $\Diamond\psi \in \Delta$, contradicting the fact that $\psi \in J$.
  
  Applying the Lindenbaum lemma to the expression in~\eqref{eq:Cd} yields
  a prime theory $\Pi$, and extending this to an EP-theory using
  Lemma~\ref{lem:prim-seg-exist}
  yields an EP-theory such that $(\Delta, J) R_{\Lambda} (\Pi, P)$
  and $(\Sigma, S) \subsetsim (\Pi, P)$.
\end{proof}

\begin{lemma}[\rocqdoc{Complepth.CK_IK.common_epth_conditions.html\#CF_stable_Idb}]
  If $\axref{ax:Idb} \in \Lambda$ then $\mo{F}_{\Lambda}$ satisfies~\eqref{ax:Idb-suff}.
\end{lemma}
\begin{proof}
  Suppose $\axref{ax:Idb} \in \Lambda$ and $(\Gamma, I) R_{\Lambda} (\Delta, J)$ where $(\Delta, J) \neq \canbomb$.
  First, we claim that
  \begin{equation}\label{eq:Idb-1}
    \Gamma \cup \{ \Diamond\phi \mid \phi \in \Delta \}
      \not\vdash_{\Lambda} \{ \Box\psi \mid \psi \notin \Delta \}.
  \end{equation}
  Suppose not, then by compactness we can find $\phi_1, \ldots, \phi_n \in \Delta$
  and $\psi_1, \ldots, \psi_m \notin \Delta$ such that
  \begin{equation}\label{eq:Idb-2}
    \Gamma, \Diamond\phi_1, \ldots, \Diamond\phi_n
      \vdash_{\Lambda} \Box\psi_1 \vee \cdots \vee \Box\psi_m.
  \end{equation}
  Set $\phi := \phi_1 \wedge \cdots \wedge \phi_n$ and
  $\psi := \psi_1 \vee \cdots \vee \psi_m$.
  Then we have $\phi \in \Delta$ and $\psi \notin \Delta$ and~\eqref{eq:Idb-2}
  entails
  \begin{equation*}
    \Gamma, \Diamond\phi \vdash_{\Lambda} \Box\psi.
  \end{equation*}
  By the deduction theorem 
  $\Gamma \vdash_{\Lambda} \Diamond\phi \to \Box\psi$,
  so that $\axref{ax:Idb}$ and modus ponens yield
  $\Gamma \vdash_{\Lambda} \Box(\phi \to \psi)$.
  Since $\Gamma$ is deductively closed this gives $\Box(\phi \to \psi) \in \Gamma$,
  and by definition of $R_{\Lambda}$ we get $\phi \to \psi \in \Delta$,
  contradicting the fact that $\phi \in \Delta$ and $\psi \notin \Delta$.
  So~\eqref{eq:Idb-1} must hold, and we can use the Lindenbaum lemma to find
  a prime theory $\Gamma'$ that contains $\Gamma$ and $\Diamond\phi$ for all
  $\phi \in \Delta$, and avoids $\Box\psi$ for all $\psi \notin \Delta$.
  Extending this to the EP-theory $(\Gamma', I')$ where $I' = \emptyset$ when $\DIA \BOT \in \Gamma'$ and $I = \bset{\BOT}$ otherwise yields
  $(\Gamma, I') \subsetsim (\Gamma', I')$
  and $(\Gamma', I') R_{\Lambda} (\Delta, J)$.
  
  Now let $(\Sigma, S)$ be an EP-theory such that $(\Gamma', \emptyset) \subsetsim (\Sigma, S)$.
  We need to find some EP-theory $(\Pi, P)$ such that $(\Sigma, S) R_{\Lambda} (\Pi, P)$
  and $(\Delta, J) \subsetsim (\Pi, P)$.
  This can be done using an argument similar to that in the proof of
  Lemma~\ref{lem:Cd}. So $\mo{F}_{\Lambda}$ satisfies~\eqref{ax:Idb-suff},
  hence validates $\axref{ax:Idb}$, as desired.

  When $(\Delta, J) = \canbomb$, using the same EP-theory~$\canbomb$ will satisfy all the conditions.
\end{proof}

  So we recover the completeness theorem from~\cite[Theorem~VI.1]{GroShiClo25},
  but using a single canonical model construction.

\begin{theorem}
  For each $\Lambda \subseteq \{ \axref{ax:Nd}, \axref{ax:Cd}, \axref{ax:Idb} \}$,
  the logic $\CK \oplus \Lambda$ is sound and strongly complete with respect to the
  class of frames satisfying the corresponding frame conditions
  from Definition~\ref{def:CK-IK-corr}.
\end{theorem}

\section{Superintuitionistic axioms}\label{sec:super}
  Extensions of $\CK$ need not be restricted to axioms involving
  modal operators. Indeed, there are many interesting non-modal axioms
  giving rise to a superintuitionistic propositional base.
  For instance, the G\"odel-Dummett axiom yields the superintuitionsitic
  logic of finite chains (see Example~\ref{exm:GD})
  and adding the axiom of excluded middle brings us to a classical
  propositional basis (Example~\ref{exm:em}).

  In this section we investigate canonicity of intuitionistic axioms,
  i.e.~axioms that do not contain modal operators.
  More precisely, we prove that any d-persistent intuitionistic formula
  is canonical.
  The phenomenon of d-persistence is well understood~\cite[Section~10]{chagrov_modal_1997},
  hence this yields a large class of canonical intuitionistic axioms,
  thereby improving the applicability of our canonical model construction.

\subsection{Intuitionistic formulas and d-persistence}

  By an \emph{intuitionistic formula} we mean a formula $\phi \in \Lan$
  that does not contain any modal operators.
  These can be interpreted in preordered sets~\cite{Krip65},
  which we will call \emph{intuitionistic frames}.
  By a \emph{frame} we still mean a CK-frame in the sense of
  Definition~\ref{def:ck-frame}.

\begin{definition}[\rocqdoc{SuperInt_canonical.intuitionistic.html\#iframe}]
  An \emph{intuitionistic frame} is a pair $\mo{F} = (W, \leq)$ consisting of a
  nonempty domain $W$ with a reflexive transitive relation $\leq$.
  An \emph{intuitionistic model} extends this with a valuation
  $V : \Prop \to\up(W, \leq)$.
  Intuitionistic formulas are interpreted via the clauses from
  Definition~\ref{def:ck-model}, with the exception that no world
  satisfies $\bot$~(\rocqdoc{SuperInt_canonical.intuitionistic.html\#iforces}).
\end{definition}

\begin{definition}[\rocqdoc{SuperInt_canonical.intuitionistic.html\#igeneral_frame}]
  A \emph{general intuitionistic frame} is a tuple $(W, \leq, A)$
  such that $(W, \leq)$ is an intuitionistic frame and
  $A \subseteq \up(W, \leq)$ is a collection of upsets
  that contains $\emptyset$ and is closed under binary intersections,
  binary unions, and under the operator $\Rightarrow$~(\rocqdoc{SuperInt_canonical.intuitionistic.html\#iimp}) given by
  \begin{equation*}
    a \Rightarrow b := \{ w \in W \mid \text{for all } v \in W, \text{ if } w \leq v \text{ and } v \in a \text{ then } v \in b \}.
  \end{equation*}
  An \emph{admissible valuation} for a general frame $(W, \leq, A)$
  is a map $V : \Prop \to A$, and validity on $(W, \leq, A)$ is
  defined as validity for all models of the form $(W, \leq, V)$ where
  $V$ is an admissible valuation~(\rocqdoc{SuperInt_canonical.intuitionistic.html\#igvalid}).
\end{definition}

  If $(W, \leq, A)$ is a general intuitionistic frame and
  $a \in A$, then we define $-a$ to be the complement of $a$ in $W$.
  Moreover, we let $-A := \{ -a \mid a \in A \}$.

\begin{definition}
  A general intuitionistic frame $(W, \leq, A)$ is called
  \begin{itemize}
    \item \emph{refined} if $w \not\leq v$ implies that $w \in a$ and $v \notin a$ for some $a \in A$~(\rocqdoc{SuperInt_canonical.intuitionistic.html\#irefined});
    \item \emph{compact} if $\bigcap \mc{B} \neq \emptyset$
          for any $\mc{B} \subseteq A \cup -A$ with the finite intersection property~(\rocqdoc{SuperInt_canonical.intuitionistic.html\#icompact});
    \item \emph{descriptive} if it is refined and compact, and $\leq$ is a partial order~(\rocqdoc{SuperInt_canonical.intuitionistic.html\#poset_descriptive}).
  \end{itemize}
  If $\mo{D} = (W, \leq, A)$ is a descriptive intuitionistic frame,
  then $\kappa\mo{D} := (W, \leq)$ denotes the underlying intuitionistic frame.
\end{definition}

\begin{definition}[\rocqdoc{SuperInt_canonical.preorder_quotient.html\#poset_d_persistent}]
  An intuitionistic formula $\phi$ is called \emph{d-persistent}
  if $\mo{D} \Vdash \phi$ implies $\kappa\mo{D} \Vdash \phi$
  for every descriptive intuitionistic frame $\mo{D}$.
\end{definition}

  For intuitionistic axioms, d-persistence can be proved directly
  or using tools such as the Blok-Esakia theorem,
  see e.g.~\cite[Section~9.6]{chagrov_modal_1997}.
  In particular, this result implies that an intuitionistic axiom is
  d-persistent whenever its G\"odel-McKinsey-Tarski (GMT) translation
  is a (classical) Sahlqvist formula~\cite[Section~3.6]{blackburn_modal_2001}.
  We give some examples of d-persistent intuitionistic axioms.

\begin{example}\label{exm:GD}
  A well-known axiom that can be added to intuitionistic logic
  is the G\"odel-Dummett axiom
  \begin{enumerate}
  \itemindent=2em
    \myitem{$\mathsf{lc}$}\label{ax:lc}
            $(\phi \to \psi) \vee (\psi \to \phi)$,
  \end{enumerate}
  which is also called the axiom of linear chains~\cite{dummett_modal_1959}.
  The GMT translation~(\rocqdoc{SuperInt_canonical.gmt_examples.html\#gmt}) of its proposition instance
  is
  \begin{equation*}
    \mathrm{GMT}((p \to q) \vee (q \to p))
      = \Box(\Box p \to \Box q) \vee \Box(\Box q \to \Box p).
  \end{equation*}
  This is equivalent to the Sahlqvist formula
  $(\Diamond(\Box p \wedge \Diamond\neg q) \wedge \Diamond(\Box q \wedge \Diamond\neg p)) \to \bot$~(\rocqdoc{SuperInt_canonical.gmt_examples.html\#LC_gmt_equivalent},\rocqdoc{SuperInt_canonical.gmt_examples.html\#LC_sahlqvist_shape}),
  so $\axref{ax:lc}$ is d-persistent~(\rocqdoc{SuperInt_canonical.intuitionistic_examples.html\#LC_d_persistent}).

  Adding $\axref{ax:lc}$ to intuitionistic logic yields
  the superintuitionistic logic of (finite) linear chains.
  Many modal extensions of this logic, known as G\"odel modal logics,
  have been investigated~\cite{CaiRod15,CaiMetRodTuy22},
  sometimes with only one of the modalities and with various additional axioms
  governing the modalities~\cite{CaiRod11,MetOli11}.
  These logics play an important role in the study of fuzzy logics,
  where truth values are taken from the unit interval.
\end{example}

\begin{example}\label{exm:kc}
  As another example, consider the following weak version of excluded middle:
  \begin{enumerate}
  \itemindent=2em
    \myitem{$\mathsf{kc}$}\label{ax:kc}
            $\neg\phi \vee \neg\neg\phi$
  \end{enumerate}
\noindent
  The axiom name $\axref{ax:kc}$ is said to originate from
  Dummett and Lemmon~\cite{dummett_modal_1959}, who used $\axref{ax:lc}$ to
  denote the linear calculus, and K alphabetically precedes L.
  The extension of intuitionistic logic with $\axref{ax:kc}$ is  known as G\"odel-Dummett logic~\cite{Car14},
  Jankov logic~\cite{jankov_calculus_1968} and
  De Morgan logic~\cite{Iem05}.
  It dates back to the principle of
  \emph{excluded third} noted by Brouwer~\cite[Page~1245]{Bro48},
  who called it the simple principle of testability.
  In this context, it states that every property $p$ must either be
  consistent (so that $\neg\neg p$ holds) or false ($\neg p$ holds).

  To see that $\axref{ax:kc}$ is d-persistent, we can compute and
  simplify the GMT of its proposition instance via
  \begin{equation*}
    \mathrm{GMT}(\neg p \vee \neg\neg p)
      \ \equiv\ \Box\neg\Box p \vee \Box\neg\Box\neg\Box p
      \ \equiv\ \neg\Diamond\Box p \vee \Box\Diamond\Box p
      \ \equiv\ \Diamond\Box p \to \Box\Diamond\Box p.
  \end{equation*}
  Since this is a (classical) Sahlqvist axiom, it follows that
  $\axref{ax:kc}$ is d-persistent~(\rocqdoc{SuperInt_canonical.kp.html\#KC_d_persistent}).
\end{example}

  The next example highlights that, due to the crucial use of
  preorders in our canonical models and the presence of an exploding world,
  correspondence conditions are not always what one would expect.

\begin{example}\label{exm:em}
  Recall that the axiom of excluded middle reads
  \begin{enumerate}
  \itemindent=2em
    \myitem{$\mathsf{em}$}\label{ax:em}
            $\phi \vee \neg\phi$,
  \end{enumerate}
  which can again be shown to be d-persistent~(\rocqdoc{SuperInt_canonical.intuitionistic_examples.html\#EM_d_persistent}).
  Interestingly, on frames this does not correspond to the intuitionistic
  accessibility relation being equality but rather to it being symmetric:
  \begin{enumerate}\itemindent=4em
    \myitem{\ref{ax:em}-suff}\label{ax:em-suff} \;
            $\forall x \forall y((x \leq y \land y \neq \expl) \to (y \leq x))$~(\rocqdoc{SuperInt_canonical.superint.html\#EM_suff})
  \end{enumerate}
  Of course, when $\leq$ is a partial order, this collapses to equality.
  Another interesting aspect of $\axref{ax:em}$ is that adding it to
  $\CK$ does not return the classical modal logic $\mathsf{K}$,
  as opposed to e.g.~$\IK \oplus \axref{ax:em}$.
  In fact, in $\CK \oplus \axref{ax:em}$ the $\Box$~operator is normal
  but $\Diamond$ is only monotone~(\rocqdoc{SuperInt_canonical.em_modalities.html\#CK_EM_diamond_monotone},\rocqdoc{SuperInt_canonical.em_modalities.html\#CK_EM_fails_diamond_bottom}), so the modalities are not inter-definable~(\rocqdoc{SuperInt_canonical.em_modalities.html\#CK_EM_box_not_definable},\rocqdoc{SuperInt_canonical.em_modalities.html\#CK_EM_diamond_not_definable}).
\end{example}

\subsection{General frames}

  To connect the canonical model to descriptive intuitionistic frames,
  we use general (CK-)frames, defined next.

\begin{definition}[\rocqdoc{Algebra.General_frames.general_frames.html\#general_frame}]\label{def:gen-frm}
  A \emph{general (CK-)frame}
  is a tuple $\mo{G} = (W, \expl, \leq, R, A)$
  where
  $(W, \expl, \leq, R)$ is a frame and $A \subseteq \up(W, \leq)$ is a
  collection of \emph{admissible upsets} each containing $\expl$,
  such that $A$ contains
  $\{ \expl \}$ and is closed under binary intersections, binary unions,
  and the operators $\Rightarrow, \dbox, \ddiamond$ defined as follows:
  \begin{align*}
    a \Rightarrow b &:= \{ w \in W \mid \text{for all } v \in W, \text{ if } w \leq v \text{ and } v \in a \text{ then } v \in b \} \\
    \dbox a &:= \{ w \in W \mid \text{for all } v, u \in W, \text{ if } w \leq v R u \text{ then } u \in a \} \\
    \ddiamond a &:= \{ w \in W \mid \text{for all } v \in W, \text{ if } w \leq v \text{ then } vRu \text{ and } u \in a \text{ for some } u \in W \}
  \end{align*}
  An \emph{admissible valuation} for $\mo{G}$ is a valuation $V$ that
  assigns to each proposition letter a set in $A$.
  A \emph{general (CK-)model}~(\rocqdoc{Algebra.General_frames.general_frames.html\#general_model}) is a tuple $\mo{M} = (W, \expl, \leq, R, A, V)$
  consisting of a general frame $(W, \expl, \leq, R, A)$ (on which
  $\mo{M}$ is based) and an admissible valuation $V$.
  
  A formula $\phi$ is valid on a general frame
  $\mo{G} = (W, \expl, \leq, R, A)$ if $\llb \phi \rrb^{\mo{M}} = W$
  for every general model based on $\mo{G}$~(\rocqdoc{Algebra.General_frames.general_frames.html\#general_valid}).
\end{definition}

\begin{definition}[\rocqdoc{Sahlqvist_epth.canonical_general.html\#canonical_general_frame}]\label{def:canon-gen-frm}
  The \emph{canonical general frame} for a set $\Lambda$ of axioms is given by
  \begin{equation*}
    \mo{G}_{\Lambda} := (W_{\Lambda}, \expl_{\Lambda}, \subsetsim, R_{\Lambda}, A_{\Lambda}),
  \end{equation*}
  where $W_{\Lambda}, \expl_{\Lambda}, \subsetsim$ and $R_{\Lambda}$
  are defined as in Definition~\ref{def:can-mod},
  and $A_{\Lambda}$ consists of all sets of the form
  \begin{equation*}
    S(\phi) := \{ (\Gamma, I) \in W_{\Lambda} \mid \phi \in \Gamma \}
  \end{equation*}
  for $\phi \in \Lan$.
\end{definition}

  Then it follows immediately from the truth lemma (Lemma~\ref{lem:truth}) that
  $A_{\Lambda}$ contains $\{ \expl_{\Lambda} \}$ and that it is closed under the required
  operators from Definition~\ref{def:gen-frm},
  so $\mo{G}_{\Lambda}$ is a general frame.
  Besides, we note that the frame $\kappa\mo{G}_{\Lambda}$ is the
  canonical frame $\mo{F}_{\Lambda}$, i.e.~the frame
  underlying the canonical model $\mo{M}_{\Lambda}$.
  While validity of axioms in $\Lambda$ on $\mo{F}_{\Lambda}$ is a special property
  (canonicity), validity on $\mo{G}_{\Lambda}$ always holds:

\begin{proposition}[\rocqdoc{Sahlqvist_epth.canonical_general.html\#canonical_general_validates}]\label{prop:adm-val}
  If $\phi \in \Lambda$, then $\mo{G}_{\Lambda} \Vdash \phi$.
\end{proposition}
\begin{proof}
  Let $V$ be any admissible valuation and let $\phi'$ be an instance of $\phi$.
  For each proposition letter $p$ occurring in $\phi'$, since $V(p) \in A_{\Lambda}$,
  there exists some formula $\chi_p$ such that $V(p) = S(\chi_p)$.
  Let $\sigma$ be the substitution given by $\sigma(p) = \chi_p$
  for $p$ occurring in $\phi'$, and $\sigma(p) = p$ for all other proposition letters.
  Then a routine induction shows that for every subformula $\psi$ of $\phi'$ we have
  \begin{equation*}
    (\mo{F}_{\Lambda}, V), w \Vdash \psi \iff (\mo{F}_{\Lambda}, V_{\Lambda}), w \Vdash \psi^{\sigma}
  \end{equation*}
  for all $w \in W_{\Lambda}$.
  Since $(\mo{F}_{\Lambda}, V_{\Lambda})$ validates every substitution
  instance of $\phi$, including $(\phi')^{\sigma}$,
  it follows that $(\mo{F}_{\Lambda}, V) \Vdash \phi'$.
\end{proof}

\subsection{d-Persistent intuitionistic formulas are canonical}

  Recall that we define the relation $\sim$ on a frame
  $\mo{F} = (W, \expl, \leq, R)$ by $w \sim v$ if $w \leq v \leq w$.
  Then $\sim$ is an equivalence relation on $W$.
  Let us denote the equivalence class of a world $w \in W$ by $w^{\sim}$.

  We say that a world is \emph{proper} if it is not the exploding world.
  When proving canonicity, we can focus on canonical frames with at least
  one proper world, because when $W_{\Lambda} = \{ \expl_{\Lambda} \}$,
  validity of any axiom is trivial~(\rocqdoc{SuperInt_canonical.d_persistence.html\#exploding_only_valid}).

\begin{definition}[\rocqdoc{SuperInt_canonical.reduct.html\#reduct_frame}]
  The \emph{intuitionistic reduct} of a frame $\mo{F} = (W, \expl, \leq, R)$
  with at least one proper world
  is given by $\mo{F}^- := (W^-, \leq^-)$, where
  $W^- := \{ w^{\sim} \mid w \in W, w \neq \expl \}$
  and $w^{\sim} \leq^- v^{\sim}$ if and only if $w \leq v$~(\rocqdoc{SuperInt_canonical.reduct.html\#cluster_of_le}).

  For $a \subseteq W$, let $a^- := \{ w^{\sim} \in W^- \mid w \in a \}$~(\rocqdoc{SuperInt_canonical.reduct.html\#reduce_set}).
  Then the \emph{intuitionistic reduct} of a general frame
  $\mo{G} = (W, \expl, \leq, R, A)$ is defined as
  $\mo{G}^- := (W^-, \leq^-, A^-)$, where $A^- := \{ a^- \mid a \in A \}$~(\rocqdoc{SuperInt_canonical.reduct.html\#reduct_admissible_iff}).

  Finally, we extend this to models by defining the reduct of a valuation
  $V$ for $\mo{F}$ or $\mo{G}$ by $V^-(p) := V(p)^- = \{ w^{\sim} \in W^- \mid w \in V(p) \}$.
\end{definition}

\begin{lemma}[\rocqdoc{SuperInt_canonical.reduct.html\#reduct_general}]
  If $\mo{G} = (W, \expl, \leq, R, A)$ is a general frame with at least
  one proper world,
  then $\mo{G}^- = (W^-, \leq^-, A^-)$ is a general intuitionistic frame.
\end{lemma}

\begin{proof}
  Since $\{ \expl \} \in A$ we have $\emptyset = \{ \expl \}^- \in A^-$.
  For all $a, b \in A$ we have $a^- \cap b^- = (a \cap b)^-$ and
  $a^- \cup b^- = (a \cup b)^-$ and $a^- \Rightarrow b^- = (a \Rightarrow b)^-$,
  so $A^-$ is also closed under binary intersections, binary unions,
  and under $\Rightarrow$.
\end{proof}

  We note that the reduct of a canonical (general) frame for $\Lambda$
  is based on the set of all proper $\Lambda$-prime theories.

\begin{lemma}\label{lem:ck-to-int-frm}
  For any frame $\mo{F}$ and general frame $\mo{G}$ with at least one
  proper world, and for every valuation $V$ for $\mo{F}$
  and every modality-free formula $\phi$:
  \begin{enumerate}
    \item $(\mo{F}, V), w \Vdash \phi$ iff $(\mo{F}^-, V^-), w^- \Vdash \phi$ for every proper world $w$\hspace{0.2cm}$(\rocqdoc{SuperInt_canonical.reduct.html\#reduct_forces})$;
    \item $\mo{F} \Vdash \phi$ if and only if $\mo{F}^- \Vdash \phi$\hspace{0.2cm}$(\rocqdoc{SuperInt_canonical.reduct.html\#reduct_fvalid_iff})$;
    \item $\mo{G} \Vdash \phi$ if and only if $\mo{G}^- \Vdash \phi$\hspace{0.2cm}$(\rocqdoc{SuperInt_canonical.reduct.html\#reduct_general_valid_iff})$.
  \end{enumerate}
\end{lemma}

\begin{proof}
  The first item follows from a routine induction on the structure of
  $\phi$, using the fact that having $\expl$ as an intuitionistic successor
  does not affect the interpretation of any intuitionistic formula.
  The second and third items follow from the fact that valuations for
  $\mo{F}$ and $\mo{G}$ correspond bijectively with valuations for
  $\mo{F}^-$ and $\mo{G}^-$, respectively.
\end{proof}

  Note that if $\mo{F}$ is a canonical frame, then its intuitionistic
  reduct has proper prime theories as worlds, ordered by inclusion.

\begin{proposition}[\rocqdoc{SuperInt_canonical.d_persistence.html\#canonical_reduct_poset_descriptive}]
  If $\mo{G}_{\Lambda}$ is a general canonical frame with at least one
  proper world, then $\mo{G}_{\Lambda}^-$ is a descriptive intuitionistic frame.
\end{proposition}
\begin{proof}
  To see that $\mo{G}_{\Lambda}^-$ is refined,
  suppose $\Gamma \not\subseteq \Delta$ in $W_{\Lambda}^-$.
  Then there exists some $\phi \in \Lan$ such that
  $\phi \in \Gamma$ and $\phi \notin \Delta$,
  so that $\Gamma \in S(\phi)^- \in A^-$ and $\Delta \notin S(\phi)^-$.

  For compactness, suppose $\mc{B} \subseteq A^- \cup -(A^-)$ has the finite intersection property.
  Let $\Phi := \{ \phi \in \Lan \mid S(\phi)^- \in \mc{B} \}$
  and $\Psi := \{ \psi \in \Lan \mid -S(\psi)^- \in \mc{B} \} \cup \{ \bot \}$.
  We claim that
  \begin{equation*}
    \Phi \not\vdash_{\Lambda} \Psi.
  \end{equation*}
  If this were false, then $\Phi \vdash_{\Lambda} \Psi$,
  so by compactness there exist $\phi_1, \ldots, \phi_n \in \Phi$
  and $\psi_1, \ldots, \psi_m \in \Psi$ such that
  $\phi_1, \ldots, \phi_n \vdash_{\Lambda} \psi_1 \vee \ldots \vee \psi_m$.
  But this implies that any prime filter in
  $S(\phi_1)^- \cap \cdots \cap S(\phi_n)^-$ contains one of $\psi_1, \ldots, \psi_m$.
  Since the inconsistent prime filter is not in $W_{\Lambda}^-$,
  this means that the intersection of the finite subset
  $\{ S(\phi_1)^-, \ldots, S(\phi_n)^-, -S(\psi_1)^-, \ldots, -S(\psi_m)^- \} \subseteq \mc{B}$ is empty, contradicting the assumption that $\mc{B}$ has the
  finite intersection property.

  So we can use the Lindenbaum lemma to extend $\Phi$ to a prime
  filter $\Gamma$ avoiding $\Psi$, which is proper because $\bot \in \Psi$.
  By Lemma~\ref{lem:prim-seg-exist}
  this can be extended to some EP-theory $(\Gamma, I)$,
  hence we have $\Gamma \in W_{\Lambda}^-$.
  By construction $\Gamma \in \bigcap \mc{B}$, as desired.
\end{proof}

\begin{theorem}[\rocqdoc{SuperInt_canonical.d_persistence.html\#poset_d_persistent_canonical}]\label{thm:d-pers-canon}
  Let $\phi$ be a d-persistent intuitionistic formula.
  Then $\phi$ is canonical.
\end{theorem}
\begin{proof}
  Suppose the axiom schema corresponding to $\phi$ is in $\Lambda$.
  If the canonical frame $\mo{G}_{\Lambda}$ is based on $W_{\Lambda} = \{ \expl_{\Lambda} \}$, then $\phi$ is trivially valid.
  Otherwise we have $\mo{G}_{\Lambda} \Vdash \phi$ by Proposition~\ref{prop:adm-val}.
  By Lemma~\ref{lem:ck-to-int-frm}(3) we get
  $\mo{G}_{\Lambda}^- \Vdash \phi$, and
  since $\mo{G}_{\Lambda}^-$ is descriptive and $\phi$ is assumed to be
  d-persistent, we get $\mo{F}_{\Lambda}^- \Vdash \phi$.
  Lemma~\ref{lem:ck-to-int-frm}(2) then yields validity of $\phi$
  on $\mo{F}_{\Lambda}$,
  hence by Lemma~\ref{lem:every-subs-inst} every substitution instance
  of $\phi$ is valid on $\mo{F}_{\Lambda}$.
  We conclude that $\phi$ is canonical.
\end{proof}

\begin{example}
  Theorem~\ref{thm:d-pers-canon} proves canonicity of the axioms
  discussed in Examples~\ref{exm:GD}~(\rocqdoc{SuperInt_canonical.canonicity.html\#LC_canonical}), \ref{exm:kc}~(\rocqdoc{SuperInt_canonical.canonicity.html\#KC_canonical}) and~\ref{exm:em}~(\rocqdoc{SuperInt_canonical.canonicity.html\#EM_canonical}).
  Other examples of d-persistent, hence canonical, intuitionistic
  axioms include the following.
  \begin{enumerate}
    \item Hosoi's axiom~\cite{Hos66}~(\rocqdoc{SuperInt_canonical.intuitionistic_examples.html\#Hosoi},\rocqdoc{SuperInt_canonical.canonicity.html\#Hosoi_canonical})
          \begin{equation*}
            \phi \vee (\phi \to \psi) \vee \neg \psi
          \end{equation*}
          axiomatises the superintuitionistic logic of the two-point rooted frame.
          It is equivalent~(\rocqdoc{SuperInt_canonical.hosoi_schemes.html\#Hosoi_Smetanich_schemes_equivalent}) to Smetanich's axiom~\cite{Smo73,ZakWolCha01}~(\rocqdoc{SuperInt_canonical.intuitionistic_examples.html\#Smetanich},\rocqdoc{SuperInt_canonical.canonicity.html\#Smetanich_canonical})
          \begin{equation*}
            (\neg \psi \to \phi) \to (((\phi \to \psi) \to \phi) \to \phi).
          \end{equation*}
          Hosoi's axiom is d-persistent~(\rocqdoc{SuperInt_canonical.intuitionistic_examples.html\#Hosoi_d_persistent}) because
          the GMT translation of its
          proposition instance can be rewritten to a Sahlqvist formula~(\rocqdoc{SuperInt_canonical.gmt_examples.html\#Hosoi_gmt_sahlqvist}) as follows:
          \begin{align*}
            \mathrm{GMT}(p \vee (p \to q) \vee \neg q)
              &= \Box p \vee \Box(\Box p \to \Box q) \vee \Box\neg\Box q \\
              &\equiv \Box p \vee \Box(\neg(\Box p \wedge \neg\Box q)) \vee \neg\Diamond\Box q \\
              &\equiv \Box p \vee \neg\Diamond(\Box p \wedge \neg\Box q) \vee \neg\Diamond\Box q \\
              &\equiv (\Diamond(\Box p \wedge \neg\Box q) \wedge \Diamond\Box q) \to \Box p
          \end{align*}
    \item The Kreisel-Putnam axiom~\cite{KrePut57}~(\rocqdoc{SuperInt_canonical.kp.html\#KP},\rocqdoc{SuperInt_canonical.canonicity.html\#KP_canonical}) reads
          \begin{equation*}
            (\neg \phi \to (\psi \lor \chi)) \to ((\neg \phi \to \psi) \lor (\neg \phi \to \chi)).
          \end{equation*}
          This can be seen to be d-persistent~(\rocqdoc{SuperInt_canonical.kp.html\#KP_d_persistent}) by combining
          Exercise~2.10 and Theorems~5.44 and~10.22 from~\cite{chagrov_modal_1997}.
  \end{enumerate}
\end{example}

\section{Canonicity of Sahlqvist formulas}\label{sec:Sahl}
  In~\cite{GroShiClo26}, Sahlqvist-style correspondence and canonicity results
  were proved for $\CK$, giving rise to completeness results for any extension
  of $\CK$ with CK-Sahlqvist formulas~(\rocqdoc{Sahlqvist.sahlqvist_completeness.html\#sahlqvist_soundness_and_completeness}).
  However, since the axioms~\eqref{ax:Cd} and~\eqref{ax:Idb} are not Sahlqvist,
  this did not give rise to automatic completeness results for extensions of
  $\CK \oplus \eqref{ax:Cd}$ or $\CK \oplus \eqref{ax:Idb}$ or indeed $\IK$
  with CK-Sahlqvist axioms.
  We restore this compatibility by showing that all CK-Sahlqvist formulas
  are canonical in the sense of Definition~\ref{def:canonical}.

\subsection{Sahlqvist formulas for CK}

  We briefly recall the definition of a Sahlqvist formula for $\CK$
  and the accompanying Sahlqvist-style correspondence and canonicity results
  from~\cite{GroShiClo26}.

\begin{definition}[\rocqdoc{Sahlqvist_prelims.sahlqvist_syntax.html\#sahlqvist}]\label{def:Sahl} \
  \begin{enumerate}
    \item A formula $\phi \in \Lan$ is called \emph{positive}~(\rocqdoc{Sahlqvist_prelims.sahlqvist_syntax.html\#positive}) if it
          is constructed from
          proposition letters, $\top$, $\bot$, $\wedge$, $\vee$, $\Box$ and $\Diamond$.
    \item A \emph{boxed atom}~(\rocqdoc{Sahlqvist_prelims.sahlqvist_syntax.html\#boxed_atom_form}) is a formula of the form
          $\Box^n p$, where $p \in \Prop$.
          We view $p = \Box^0p$ as a boxed atom as well.
    \item A \emph{CK-Sahlqvist antecedent}~(\rocqdoc{Sahlqvist_prelims.sahlqvist_syntax.html\#antecedent}) is a formula constructed from boxed
          atoms using $\top$, $\bot$, $\wedge$ and $\vee$.
    \item A \emph{CK-Sahlqvist formula} is an implication 
          $\phi \to \psi$ where $\phi$ is a CK-Sahlqvist antecedent
          and $\psi$ is a positive formula.
  \end{enumerate}
\end{definition}

\begin{example}
  Examples of CK-Sahlqvist formulas~(\rocqdoc{Sahlqvist_prelims.sahlqvist_recognition.html\#recognise_sahlqvist_correct}) include:
  \begin{multicols}{2}
  \begin{enumerate}\itemindent=2em
    \myitem{$\mathsf{T_{\Box}}$} 
          $\Box \phi \to \phi$
    \myitem{\ref{ax:cTb}}
          $\phi \to \Box\phi$
    \myitem{$\mathsf{4_{\Box}}$}
          $\Box \phi \to \Box\Box \phi$
    \myitem{$\mathsf{c4_{\Box}}$} \label{ax:c4b}
          $\Box\Box \phi \to \Box \phi$
    \myitem{$\mathsf{T_{\Diamond}}$}
          $\phi \to \Diamond \phi$
    \myitem{$\mathsf{D}$} \label{ax:D}
          $\Box \phi \to \Diamond \phi$
    \myitem{$\mathsf{B}_{\Box}$} \label{ax:Bb}
          $\phi \to \Box\Diamond \phi$
    \myitem{$\mathsf{w4_{\Box}}$} \label{ax:w4b}
          $(\phi \wedge \Box \phi) \to \Box\Box \phi$
  \end{enumerate}
  \end{multicols}
\end{example}

  This gave rise to the following Sahlqvist-style correspondence result.

\begin{myfact}[{\cite[Theorem~52]{GroShiClo26}}~\rocqdoc{Sahlqvist_prelims.sahlqvist_compiler.html\#sahlqvist_first_order_correspondence}]
  Every CK-Sahlqvist formula has a computable, first-order, global correspondent on frames.
\end{myfact}

  Furthermore, an analogue of Sahlqvist canonicity was proved.
  Interestingly, this required a specialised type of general frame
  (see Definition~\ref{def:gen-frm})
  slightly different from the notion of descriptive frames
  used in~\cite{GroShiClo26}.
  We note that both Sahlqvist correspondence and canonicity
  only rely on the object-part of the duality.

\begin{definition}[\rocqdoc{Sahlqvist_prelims.semi_descriptive.html\#signed_closed}]\label{def:closed}
  If $\mo{G} = (W, \expl, \leq, R, A)$ is a general frame
  and $a \in A$, then we let $-a$ be the complement of $a$ in $W$.
  Moreover, we let $-A := \{ -a \mid a \in A \}$.
  A set $c \subseteq W$ is called \emph{closed} if
  \begin{equation*}
    c = \bigcap \{ a \cup -b \in \mathcal{P}(W) \mid a, b \in A \text{ and } c \subseteq a \cup -b \}.
  \end{equation*}
  We say that $c$ is \emph{strongly closed} if
  \begin{equation*}
    c = \bigcap \{ a \in A \mid c \subseteq a \} \cap \bigcap \{ -b \in -A \mid c \subseteq -b \}.
  \end{equation*}
\end{definition}

  The notion of a closed set suggests that $\mo{G}$ carries a topology.
  This is indeed the case:
  for any general frame $\mo{G} = (W, \expl, \leq, R, A)$,
  let $\tau_A$ be the topology generated by the (clopen) subbase $A \cup -A$.
  Then $c$ is closed in the sense of Definition~\ref{def:closed}
  if and only if it is topologically closed,
  and $\mo{G}$ satisfies~\eqref{it:D3} if and only if $(W, \tau_A)$ is compact.

\begin{definition}[\rocqdoc{Sahlqvist_prelims.semi_descriptive.html\#semi_descriptive}]\label{def:semi-descr}
  A \emph{semi-descriptive frame} is a general frame
  $\mo{G} = (W, \expl, \leq, R, A)$ that satisfies:
  \begin{enumerate}
  \itemindent=1.5em
    \myitem{D1}\label{it:D1}
          if $w \not\leq v$ then there exists $a \in A$ such that
          $w \in a$ and $v \notin a$, for all $w, v \in W$;
    \myitem{D2$'$}\label{it:D2p}
          for each $w \in W$ the set $R[w]$ is strongly closed;
    \myitem{D3}\label{it:D3}
          if $B \subseteq A \cup -A$ has the finite intersection property,
          then $\bigcap B \neq \emptyset$;
    \myitem{D4$'$}\label{it:D4p}
          for any $w \in W$ there exists $\widehat{w} \in W$ such that \\
          $w \sim \widehat{w}$ and $R[\widehat{w}] = \bigcap \{ a \in A \mid w \in \dbox a \}$.
  \end{enumerate}
\end{definition}

\begin{myfact}[{\cite[Theorem 66]{GroShiClo26}}~\rocqdoc{Sahlqvist_prelims.sahlqvist_persistence.html\#semi_descriptive_sahlqvist}]\label{fact:p-pers}
  Let $\phi$ be a CK-Sahlqvist formula. Then for every semi-descriptive frame
  $\mo{G} = (W, \expl, \leq, R, A)$ with underlying frame
  $\kappa\mo{G} = (W, \expl, \leq, R)$ we have:
  \begin{equation*}
    \mo{G} \Vdash \phi
    \quad\text{implies}\quad
    \kappa\mo{G} \Vdash \phi.
  \end{equation*}
\end{myfact}

  To prove that all Sahlqvist formulas are
  canonical in the sense of Definition~\ref{def:canonical}, we need a slight weakening.
  The only occurrence of~\eqref{it:D4p} in the lemmas leading 
  up to the proof of Fact~\ref{fact:p-pers} is in
  \cite[Lemma~58(3)]{GroShiClo26}
  (or Lemma 4.15(3) of~\cite{GroShiClo26-arxiv2}),
  where it is used to show that $R[C]$ is closed whenever
  $C$ is a closed upset. It turns out that we can achieve the
  same with a weaker condition, namely:

\begin{lemma}[\rocqdoc{Sahlqvist_prelims.semi_descriptive.html\#signed_closed_modal_image_dagger}]
  Let $\mo{G} = (W, \expl, \leq, R, A)$ be a general frame
  that satisfies~\eqref{it:D1}, \eqref{it:D2p}, \eqref{it:D3} and
  \begin{enumerate}
  \itemindent=1.5em
    \myitem{D4$^{\dagger}$}\label{it:D4d}
            for every $w \in W$ there exists $\breve{w} \in W$ \\
            \phantom{\qquad} s.t.~$w \sim \breve{w}$ and $R[\breve{w}] \cup \{ \expl \} = \bigcap \{ a \in A \mid w \in \dbox a \}$.
  \end{enumerate}
  Then for every closed upset $C$, the set $R[C]$ is closed.
\end{lemma}
\begin{proof}
  Suppose $C$ is a closed upset.
  If $C$ is empty then $R[C] = \emptyset$ is also closed.
  So suppose $C \neq \emptyset$.
  By~\eqref{it:D1} we have $w \leq \expl$ for all $w \in W$,
  so $\expl \in C$ and hence $\expl \in R[C]$.
  
  For each $w \in C$ we have $\breve{w} \in C$, because $C$ is an upset
  and $w \sim \breve{w}$. By construction, $R[w] \subseteq R[\breve{w}] \cup \{ \expl \}$,
  so that
  \begin{equation*}
    R[C] = \Big(\bigcup \{ R[\breve{w}] \mid w \in C \}\Big) \cup \{ \expl \}.
  \end{equation*}
  Suppose $v \notin R[C]$. Then $v \neq \expl$ and
  for each $w \in C$ we have $v \notin R[\breve{w}]$.
  Then by definition of $\breve{w}$ there exists some $a_w \in A$ such that
  $w \in \dbox a_w$ while $v \notin a_w$.
  This yields an open cover
  \begin{equation*}
    C \subseteq \bigcup \{ \dbox a_{w} \mid w \in C \}
  \end{equation*}
  and since $C$ is closed, hence compact,
  we can find
  $a_1, \ldots, a_n$ such that $C \subseteq \dbox a_1 \cup \cdots \cup \dbox a_n$.
  As a consequence, $-a_1 \cap \cdots \cap -a_n$ is an open set
  containing $v$ and disjoint from $R[C]$.
  This proves that $R[C]$ is closed.
\end{proof}

  Using this lemma, we can use the same proof as in
  Lemma~65 and Theorem~66 of~\cite{GroShiClo26}
  (or Lemma 4.22 and Theorem~4.23 in~\cite{GroShiClo26-arxiv2})
  to obtain the following modification of Fact~\ref{fact:p-pers}:

\begin{theorem}[\rocqdoc{Sahlqvist_prelims.sahlqvist_persistence.html\#semi_descriptive_dagger_sahlqvist}]\label{thm:Sahl}
  Let $\mo{G} = (W, \expl, \leq, R, A)$ be a general frame
  that satisfies~\eqref{it:D1}, \eqref{it:D2p}, \eqref{it:D3}
  and~\eqref{it:D4d}. Then for every CK-Sahlqvist formula $\phi$ we have:
  \begin{equation*}
    \mo{G} \Vdash \phi
    \quad\text{implies}\quad
    \kappa\mo{G} \Vdash \phi.
  \end{equation*}
\end{theorem}

\subsection{CK-Sahlqvist formulas are canonical}

  We will now use the results from~\cite{GroShiClo26} sketched above to prove
  that every CK-Sahlqvist formula is canonical.
  Recall (from Definition~\ref{def:canon-gen-frm}) that the
  \emph{canonical general frame} $\mo{G}_{\Lambda}$~(\rocqdoc{Sahlqvist_epth.canonical_general.html\#canonical_general_frame}) extends the
  canonical frame $\mo{F}_{\Lambda}$ with the collection $A_{\Lambda}$ of all upsets of the form
  $S(\phi) := \{ (\Gamma, I) \in W_{\Lambda} \mid \phi \in \Gamma \}$, where $\phi \in \Lan$.

  We aim to use Fact~\ref{fact:p-pers} to prove canonicity of CK-Sahlqvist
  formulas. To this end, we show that $\mo{G}_{\Lambda}$
  satisfies the desired properties:

\begin{proposition}[\rocqdoc{Sahlqvist_epth.canonical_general.html\#canonical_semi_descriptive_dagger}]\label{prop:can-semi-descr}
  Let $\Lambda$ be a set of axioms.
  Then $\mo{G}_{\Lambda}$ satisfies~\eqref{it:D1},
  \eqref{it:D2p}, \eqref{it:D3} and~\eqref{it:D4d}.
\end{proposition}
\begin{proof}
  We verify that $\mo{G}_{\Lambda}$ satisfies the conditions from
  Definition~\ref{def:semi-descr}.
  
  \medskip\noindent
  \textit{$\mo{G}_{\Lambda}$ satisfies~\eqref{it:D1}.} \;
    Suppose $(\Gamma, I) \not\subsetsim (\Delta, J)$.
    Then $\Gamma \not\subseteq \Delta$, so there exists some
    $\phi \in \Gamma$ such that $\phi \notin \Delta$.
    This implies that $\seg(\phi) \in A_{\Lambda}$ is an admissible set
    such that $(\Gamma, I) \in \seg(\phi)$ while $(\Delta, J) \notin \seg(\phi)$.
  
  \medskip\noindent
  \textit{$\mo{G}_{\Lambda}$ satisfies~\eqref{it:D2p}.} \;
    By definition we have for each $(\Gamma, I) \in W_{\Lambda}$:
    \begin{align*}
      R_{\Lambda}[(\Gamma, I)]
        &= \{ (\Delta, J) \in W_{\Lambda} \mid \Box^{-1}(\Gamma) \subseteq \Delta
               \text{ and } \Delta \cap I = \emptyset \} \\
        &= \bigcap \{ \seg(\phi) \mid \Box\phi \in \Gamma \}
           \cap \bigcap \{ -\seg(\psi) \mid \psi \in I \}.
    \end{align*}
    Since this is an intersection of sets in $A_{\Lambda}$ and complements of
    sets of $A_{\Lambda}$, it follows that~\eqref{it:D2p} holds.
  
  \medskip\noindent
  \textit{$\mo{G}_{\Lambda}$ satisfies~\eqref{it:D3}.} \;
    Suppose $B \subseteq A_{\Lambda} \cup -A_{\Lambda}$ has the finite intersection
    property. Let
    \begin{equation*}
      \Phi = \{ \phi \in \Lan \mid \seg(\phi) \in B \}
      \quad\text{and}\quad
      \Psi = \{ \psi \in \Lan \mid -\seg(\psi) \in B \}.
    \end{equation*}
    First we claim that there exist no $\psi_1, \ldots, \psi_m \in \Psi$ such that
    $\Phi \vdash_{\Lambda} \psi_1 \vee \cdots \vee \psi_m$.
    If this were the case, then by compactness we could find
    $\phi_1, \ldots, \phi_n \in \Phi$ such that
    $\phi_1, \ldots, \phi_n \vdash_{\Lambda} \psi_1 \vee \cdots \vee \psi_m$.
    But this entails
    \begin{equation*}
      \seg(\phi_1) \cap \cdots \cap \seg(\phi_n)
        \cap -\seg(\psi_1) \cap \cdots \cap -\seg(\psi_m) = \emptyset,
    \end{equation*}
    contradicting the assumption that $B$ has the finite intersection property.
    So we can use the Lindenbaum lemma
    to extend $\Phi$ to a prime theory $\Phi'$ that is disjoint from $\Psi$,
    and using Lemma~\ref{lem:prim-seg-exist} we can extend this to an EP-theory that
    lies in $\bigcap B$.
  
  \medskip\noindent
  \textit{$\mo{G}_{\Lambda}$ satisfies~\eqref{it:D4d}.} \;
    Let $w = (\Gamma, I)$ be any EP-theory.
    If $\Diamond\bot \in \Gamma$ then we take
    $\breve{w} = (\Gamma, \emptyset)$ to find
    \begin{align*}
      R_{\Lambda}[(\Gamma, \emptyset)]
        = \{ (\Delta, J) \in W_{\Lambda} \mid \Box^{-1}(\Gamma) \subseteq \Delta \}
        &= \bigcap \{ \seg(\phi) \mid \Box\phi \in \Gamma \} \\
        &= \bigcap \{ \seg(\phi) \mid \Gamma \in \dbox(\seg(\phi)) \}.
    \end{align*}
    If $\Diamond\bot \notin \Gamma$, we define
    $\breve{w} = (\Gamma, \{ \bot \})$.
    Then we have
    \begin{align*}
      R_{\Lambda}[(\Gamma, \{ \bot \})]
        &= \{ (\Delta, J) \in W_{\Lambda} \mid \Box^{-1}(\Gamma) \subseteq \Delta \text{ and } \bot \notin \Delta \} \\
        &= \{ (\Delta, J) \in W_{\Lambda} \mid \Box^{-1}(\Gamma) \subseteq \Delta \text{ and } (\Delta, J) \neq \expl_{\Lambda} \}
    \end{align*}
    and hence
    \begin{equation*}
      R_{\Lambda}[(\Gamma, \{ \bot \})] \cup \{ \expl_{\Lambda} \}
        = \{ (\Delta, J) \in W_{\Lambda} \mid \Box^{-1}(\Gamma) \subseteq \Delta \}
        = \bigcap \{ \seg(\phi) \mid \Gamma \in \dbox(\seg(\phi)) \}
    \end{equation*}
    as desired.
\end{proof}

  Taking stock of our theory, we can now prove:

\begin{theorem}[\rocqdoc{Sahlqvist_epth.sahlqvist_canonicity.html\#sahlqvist_canonical}]\label{thm:Sahl-I-can}
  Every CK-Sahlqvist formula is canonical.
\end{theorem}
\begin{proof}
  Let $\phi$ be a CK-Sahlqvist formula and $\Lambda$ a set of axioms containing $\phi$.
  Then $\mo{G}_{\Lambda} \Vdash \phi$ by Proposition~\ref{prop:adm-val},
  so that combining Proposition~\ref{prop:can-semi-descr} and Theorem~\ref{thm:Sahl}
  yields $\kappa\mo{G}_{\Lambda} = \mo{F}_{\Lambda} \Vdash \phi$.
\end{proof}

\section{The $\nicefrac{3}{4}$-Scott-Lemmon axioms}\label{sec:34SL}
  Recall that the class of Scott-Lemmon axioms consists of formulas of the following shape:
  \begin{enumerate}
    \itemindent=3.5em
    \myitem{$\axSL_{m,n,k,\ell}$}\label{ax:SL} \;
            $\Diamond^m\Box^n \phi \to \Box^k\Diamond^{\ell} \phi$~(\rocqdoc{Syntax.Scott_Lemmon_syntax.html\#Scott_Lemmon})
  \end{enumerate}
  and the class of $\nicefrac{3}{4}$-Scott-Lemmon axioms is obtained
  by restricting this to $\ell = 0$~(\rocqdoc{Syntax.Scott_Lemmon_syntax.html\#Scott_Lemmon_34}).

  We show that both the class of $\nicefrac{3}{4}$-Scott-Lemmon axioms,
  and the class of Scott-Lemmon axioms with $\ell = 1$~(\rocqdoc{Syntax.Scott_Lemmon_syntax.html\#Scott_Lemmon_34_one_diamond}), are canonical.
  This significantly extends the classes of canonical axioms considered in previous sections.
  In particular, we note that in Sahlqvist formulas diamonds are
  banned from the antecedent, something which is not the case for the
  $\nicefrac{3}{4}$-Scott-Lemmon axioms.
\begin{example}
  Examples of $\nicefrac{3}{4}$-Scott-Lemmon axioms that are not CK-Sahlqvist axioms include:
  \begin{multicols}{2}
  \begin{enumerate}\itemindent=1.5em
    \myitem{$\mathsf{5_{\Box}}$} \label{ax:5b}
          $\Diamond\Box \phi \to \Box \phi$
    \myitem{$\mathsf{B}_{\Diamond}$} \label{ax:Bd}
          $\Diamond \Box \phi \to \phi$
    \myitem{$\mathsf{lt}$} \label{ax:lt}
          $\Diamond \phi \to \Box \phi$
    \myitem{$\mathsf{pn}$} \label{ax:pn}
          $\Diamond\Box \phi \to \Box\Box \phi$
  \end{enumerate}
  \end{multicols}
  The axiom $\axref{ax:lt}$ can for instance be used in temporal logic
  to describe linear time, while $\axref{ax:pn}$ formalises the idea
  that possible necessity implies necessary necessity.
  Combining the present section with the results from
  Section~\ref{sec:Sahl} yields canonicity of the following axioms:
  \begin{multicols}{2}
  \begin{enumerate}\itemindent=1.5em
    \myitem{$\mathsf{fun}$} \label{ax:fun}
            $\Box \phi \leftrightarrow \Diamond \phi$
    \myitem{$\mathsf{B}$} \label{ax:B}
            $\axref{ax:Bb} \wedge \axref{ax:Bd}$
  \end{enumerate}
  \end{multicols}
  Note that $\axref{ax:fun}$ is the conjunction
  $\axref{ax:D} \wedge \axref{ax:lt}$.
  Classically, this corresponds to the modal relation of
  a Kripke frame being functional. In the constructive setting it has a more
  complicated (sufficient) frame condition: (1) each world $w$ has a modal
  successor, and (2) if $wRv$ then there exists some $w'\geq w$ such that
  $R[w'] \subseteq {\downarrow}v$.
\end{example}

\subsection{A sufficient frame condition for a class of Scott-Lemmon axioms}

We identify sufficient frame conditions for~$\axSL_{m,n,k,\ell}$ with $\ell \in \{ 0, 1 \}$.

\begin{definition}[\rocqdoc{Complepth.SL.Scott_Lemmon_conditions.html\#Scott_Lemmon_frame_condition}]\label{def:SL-suff}
  Define the frame condition $(\axSL_{m,n,k,\ell}\text{-suff})$ by:
  \begin{align*}
    \text{if } wR^kv \text{ then }
      &v R^{\ell} \expl \\
    \text{or }
      &\text{there exists } w_1 \geq w 
       \text{ such that for all } w_1'\RR w_1 \\
      &\text{there exists } w_2 \geq w_1 '
       \text{ such that for all } w_2' \RR w_2 \\
      &\text{there exists \ldots } \\
      &\text{there exists } w_m \geq w_{m-1}'
       \text{ such that for all }w_m' \RR w_m \\
      &\text{there exists } u, u' 
       \text{ such that } w_m' \leq u 
       \text{ and } u R^n u'
       \text{ and } v R^{\ell} u'
  \end{align*}
\end{definition}

  The cases where $m = 2$ and $\ell = 0$ (left) or $\ell = 1$ (right) can
  (imprecisely) be depicted as follows.
  As before, arrows indicate the intuitionistic accessibility relation and
  lines with a circle at the end denote the modal relation.
  \begin{equation*}
    \begin{tikzpicture}[xscale=1.4,yscale=1.1]
        \node (w)   at (0,0) {$w$};
        \node (v)   at (3.5,1.5) {$v$};
        \node[right] at (3.57,1.53) {$= u' \neq \expl$};
        \node (w1)  at (0,1) {$w_1$};
        \node (w1p) at (1,1) {$w_1'$};
        \node (w2)  at (1,2) {$w_2$};
        \node (w2p) at (2,2) {$w_2'$};
        \node (u)   at (2,3) {$u$};
        \draw[-Circle, bend right=30] (w) to node[below]{\footnotesize{$R^k$}} (v);
        \draw[-latex, dashed] (w) to (w1);
        \draw[-Circle] (w1) to (w1p);
        \draw[-latex, dashed] (w1p) to (w2);
        \draw[-Circle] (w2) to (w2p);
        \draw[-latex, dashed] (w2p) to (u);
        \draw[-Circle, dashed, bend left=30] (u) to node[above,yshift=3pt]{\footnotesize{$R^n$}} (v);
        \node (w)   at (6,0) {$w$};
        \node (v)   at (9.5,1.5) {$u'$};
        \node[right] at (9.57,1.44) {$\neq \expl$};
        \node (w1)  at (6,1) {$w_1$};
        \node (w1p) at (7,1) {$w_1'$};
        \node (w2)  at (7,2) {$w_2$};
        \node (w2p) at (8,2) {$w_2'$};
        \node (u)   at (8,3) {$u$};
        \node (vv)  at (8,0) {$v$};
        \draw[-Circle] (w) to node[below]{\footnotesize{$R^k$}} (vv);
        \draw[-Circle, dashed, bend right=25] (vv) to node[below, xshift=2pt]{\footnotesize{$R$}} (v);
        \draw[-latex, dashed] (w) to (w1);
        \draw[-Circle] (w1) to (w1p);
        \draw[-latex, dashed] (w1p) to (w2);
        \draw[-Circle] (w2) to (w2p);
        \draw[-latex, dashed] (w2p) to (u);
        \draw[-Circle, dashed, bend left=30] (u) to node[above,yshift=3pt]{\footnotesize{$R^n$}} (v);
    \end{tikzpicture}
  \end{equation*}
  We show that for $\ell \in \{ 0, 1 \}$, backward confluent frames 
  satisfying $(\axSL_{m,n,k,\ell}\suff)$ validate $(\axSL_{m,n,k,\ell})$.

\begin{proposition}[\rocqdoc{Complepth.SL.Scott_Lemmon_conditions.html\#sufficient_Scott_Lemmon}]
  Let $\mo{F} = (W, \expl, \leq, R)$ be a backward confluent frame,
  $\ell \in \{ 0, 1 \}$ and $m, n, k \in \mathbb{N}$.
  If $\mo{F}$ satisfies $(\axSL_{m,n,k,\ell}\suff)$ then it validates $(\axSL_{m,n,k,\ell})$.
\end{proposition}
\begin{proof}
  Suppose $\mo{F}$ is a backward confluent frame that satisfies
  $(\axSL_{m,n,k,\ell}\suff)$ and let $V$ be any valuation for $\mo{F}$.
  Let $\mo{M} = (\mo{F}, V)$, and suppose $w \in W$ is such that
  $\mo{M}, w \Vdash \Diamond^m\Box^np$.
  By Lemma~\ref{lem:boxn} it suffices to show that for all $w' \geq w$ and
  all $v$ such that $w'R^kv$, there exists some world $u'$ such that $vR^{\ell}u'$ and
  $u' \Vdash p$. Since $w' \geq w$ implies $w' \Vdash \Diamond^m\Box^np$
  by persistence (Lemma~\ref{lem:persistence}), it suffices to prove that
  for all worlds $v \in W$ such that $wR^kv$ either $v \Vdash p$ (if $\ell = 0$)
  or there exists some $R$-successor
  $u'$ of $v$ that satisfies $p$ (if $\ell = 1$).
  
  So let $v \in W$ be such that $wR^kv$.
  If $vR^{\ell}\expl$ then we can take $u' = \expl$, so suppose this is not the case.
  Then we can find some $w_1 \geq w$ as described in $(\axSL_{m,n,k,\ell}\suff)$.
  Since $w \Vdash \Diamond^m\Box^n p$, there must be some $R$-successor
  of $w_1$ that satisfies $\Diamond^{m-1}\Box^np$.
  Call this $R$-successor $w_1'$.
  Then $(\axSL_{m,n,k,\ell}\suff)$ again yields some world $w_2 \geq w_1'$,
  so there must be some $w_2' \RR w_2$ such that $w_2' \Vdash\Diamond^{m-2}\Box^np$.
  Continuing this process by picking witnesses $w_3', \ldots, w_m'$ that satisfy
  $\Diamond^{m-3}\Box^np, \ldots, \Diamond^0\Box^np$ and choosing
  $w_3, \ldots, w_m$ according to $(\axSL_{m,n,k,\ell}\suff)$ yields
  a world $w_m'$ that satisfies $\Box^np$
  and worlds $u', u$ such that $w_m' \leq u$ and $uR^nu'$ and $vR^{\ell}u'$.
  Then $w_m' \Vdash \Box^np$, so by persistence $u \Vdash \Box^np$
  and hence $u' \Vdash p$.
  Since $v R^{\ell} u'$, we have now found the desired world $u'$.
\end{proof}

\subsection{The $\nicefrac{3}{4}$-Scott-Lemmon axioms are canonical}

  Next, we prove that the canonical frames generated by these axioms satisfy the corresponding frame conditions.
  The only technical lemma we require to get there consists in exhibiting potential $R^n_\Lambda$-predecessors of EP-theories in the canonical frame.

\begin{lemma}[\rocqdoc{Complepth.SL.Scott_Lemmon_34_one_diamond_frame.html\#slf_inverse_path}]\label{lem:can-Rn}
  Let $n \geq 1$, $\Lambda$ be some set of axioms
  and $(\Delta, J)$ an EP-theory in $\mo{F}_{\Lambda}$ such that $\Delta \neq \Lan$.
  Suppose $\Gamma \subseteq \Lan$ is a prime theory such that
  $\Box^{-n}(\Gamma) \subseteq \Delta$.
  \begin{enumerate}
    \item If $(\Gamma, \emptyset)$ is an EP-theory,
          then $(\Gamma, \emptyset) R_{\Lambda}^n (\Delta, J)$.
    \item If $(\Gamma, \{ \bot \})$ is an EP-theory,
          then $(\Gamma, \{ \bot \}) R_{\Lambda}^n (\Delta, J)$.
  \end{enumerate}
\end{lemma}
\begin{proof}
  We use induction on $n$ to prove both items simultaneously.
  If $n = 1$, then the statements hold by definition
  of $R_{\Lambda}$. For the inductive step, suppose
  $\Box^{-(n+1)}(\Gamma) \subseteq \Delta$.
  Then
  \begin{equation*}
    \Box^{-1}(\Gamma) \not\vdash_\Lambda \Box^n\Delta^c
  \end{equation*}
  (where $\Delta^c$ denotes the complement of $\Delta$ with respect to the language),
  for otherwise there would exist
  $\gamma \in \Box^{-1}(\Gamma)$ and $\delta \notin \Delta$
  such that $\gamma \vdash \Box^n\delta$, which implies $\Box\gamma \vdash_\Lambda \Box^{n+1}\delta$.
  Since $\Box\gamma \in \Gamma$ and $\Gamma$ is deductively closed, this gives
  $\Box^{n+1}\delta \in \Gamma$, hence $\delta \in \Box^{-(n+1)}(\Gamma) \subseteq \Delta$,
  contradicting the fact that $\delta \in \Delta^c$.
  
  So, using the Lindenbaum lemma we can find some prime theory $\Sigma$ such that
  $\Box^{-1}(\Gamma) \subseteq \Sigma$ and $\Sigma \cap \Box^n\Delta^c = \emptyset$.
  Since $\Delta \neq \Lan$, we have $\Box^n\Delta^c \neq \emptyset$
  and hence $\Sigma \neq \emptyset$. In particular, this means $\bot \notin \Sigma$.
  Let $S = \emptyset$ if $\Diamond\bot \in \Sigma$
  and $S = \{ \bot \}$ otherwise.
  Then $(\Sigma, S)$ is an EP-theory, and since we have $\Box^{-n}(\Sigma) \subseteq \Delta$
  by construction, the induction hypothesis gives $(\Sigma, S) R_{\Lambda}^n (\Delta, J)$.
  Furthermore, again by construction,
  we have $\Box^{-1}(\Gamma) \subseteq \Sigma$,
  so by definition of $R_{\Lambda}$ we find
  $(\Gamma, \emptyset) R_{\Lambda} (\Sigma, S)$ (in case 1)
  or $(\Gamma, \{ \bot \}) R_{\Lambda} (\Sigma, S)$ (in case 2).
  Ultimately, this shows that $(\Gamma, \emptyset) R_{\Lambda}^{n+1}(\Delta, J)$
  or $(\Gamma, \{ \bot \}) R_{\Lambda}^{n+1}(\Delta, J)$,
  as desired.
\end{proof}

Now we prove canonicity for $\nicefrac{3}{4}$-Scott-Lemmon formulas,
i.e.~Scott-Lemmon formulas where $\ell = 0$.

\begin{theorem}[\rocqdoc{Complepth.SL.Scott_Lemmon_34_epth_conditions.html\#Scott_Lemmon_34_canonical}]\label{thm:34sl-can}
  The formula $(\axSL_{m,n,k,0})$ is canonical, for all $m, n, k \in \mathbb{N}$.
\end{theorem}
\begin{proof}
  Let $\Lambda$ be an arbitrary set of axioms containing $(\axSL_{m,n,k,0})$.
  We prove that the canonical frame $\mo{F}_{\Lambda}$ satisfies the frame
  condition $(\axSL_{m,n,k,0}\suff)$, hence validates $(\axSL_{m,n,k,0})$.

  Let $(\Gamma, I)$ and $(\Delta, J)$ be EP-theories such that
  $(\Gamma, I) R^n_{\Lambda} (\Delta, J)$.
  If $(\Delta, J) = \expl_{\Lambda}$ then we are done.
  If $(\Gamma, I) = \expl_{\Lambda}$ then we must have $(\Delta, J) = \expl_{\Lambda}$ and again we are done.
  So suppose neither EP-theory equals $\expl_{\Lambda}$.
  In particular, this means that $\Delta \neq \Lan$.

  For each $t \in \{ 1, \ldots, m \}$, define
  \begin{equation*}
    K_t := \{ \Diamond^{m-t}\Box^n\theta \mid \theta \notin \Delta \}.
  \end{equation*}
  Then $K_t \neq \emptyset$ for all $t \in \{ 1, \ldots, m \}$.
  Moreover, $K_t$ is upward directed: if
  $\Diamond^{m-t}\Box^n\theta, \Diamond^{m-t}\Box^n\xi \in K_t$
  then $\theta, \xi \notin \Delta$, hence $\theta \vee \xi \notin \Delta$
  because $\Delta$ is prime, so $\Diamond^{m-t}\Box^n(\theta \vee \xi) \in K_t$.
  The axiom $\eqref{ax:Kd}$ entails that
  $\Diamond^{m-t}\Box^n\theta \vdash_{\Lambda} \Diamond^{m-t}\Box^n(\theta \vee \xi)$
  and $\Diamond^{m-t}\Box^n\xi \vdash_{\Lambda} \Diamond^{m-t}\Box^n(\theta \vee \xi)$,
  witnessing that $K_t$ is upward directed.
  
  Define $w_1 := (\Gamma, K_1)$.
  We first check that this is an EP-theory. Suppose $\Diamond^{m-1}\Box^n\theta \in K_1$.
  We need to show that $\Diamond(\Diamond^{m-1}\Box^n\theta)$ is not in $\Gamma$.
  If it were in $\Gamma$, then using the axiom $(\axSL_{m,n,k,0})$ we would find
  $\Box^k\theta \in \Gamma$ and hence $\theta \in \Delta$, a contradiction.
  So $(\Gamma, K_1)$ is an EP-theory. Clearly $(\Gamma, I) \subsetsim (\Gamma, K_1)$.
  
  Let $(\Sigma_1, S_1)$ be an arbitrary EP-theory such that
  $(\Gamma, K_1) R_{\Lambda} (\Sigma_1, S_1)$ (this is our $w_1'$).
  Then $\Sigma_1 \cap K_1 = \emptyset$, and this implies that
  $(\Sigma_1, K_2)$ is an EP-theory. Clearly $(\Sigma_1, S_1) \subsetsim (\Sigma_1, K_2)$.
  We take $w_2 := (\Sigma_1, K_2)$.
  
  Continuing this process (for arbitrary $w_2', w_3', \ldots$)
  yields a chain of EP-theories $w_3 := (\Sigma_2, K_3)$ up to $w_m := (\Sigma_{m-1}, K_m)$
  such that $\Sigma_t \cap K_t = \emptyset$ for all $t \in \{ 1, \ldots, m-1 \}$.
  Furthermore, note that each of the $\Sigma_t$ is unequal to $\Lan$ because it needs to
  avoid formulas in the nonempty set $K_t$. 
  Finally, let $(\Sigma_m, S_m)$ be such that $(\Sigma_{m-1}, K_m) R_{\Lambda} (\Sigma_m, S_m)$.
  Then $\Sigma_m \cap K_m = \emptyset$.
  Unfolding the definition of $K_m$ shows that $\Sigma_m \cap \Box^n\Delta^c = \emptyset$,
  where $\Box^n\Delta^c := \{ \Box^n\theta \mid \theta \notin \Delta \}$.
  Therefore $\Box^{-n}(\Sigma_m) \subseteq \Delta$.
  Finally, we take
  \begin{equation*}
    u := \begin{cases}
          (\Sigma_m, \emptyset) &\text{if $\Diamond\bot \in \Sigma_m$} \\
          (\Sigma_m, \{ \bot \}) &\text{otherwise} \\
        \end{cases}
  \end{equation*}
  so that Lemma~\ref{lem:can-Rn}
  entails $u R_{\Lambda}^n (\Delta, J)$.
  This shows that $\mo{F}_{\Lambda}$ satisfies the frame condition
  $(\axSL_{m,n,k,0}\suff)$, as desired.
\end{proof}

\subsection{Canonicity of the dual path axioms, and much more}

  We can extend the proof of Theorem~\ref{thm:34sl-can} to allow for
  the case $\ell = 1$, thereby capturing the entire class of dual path axioms. The main modification is the adaptation of the
  definition of $K_t$, where we no longer range over $\theta \notin \Delta$
  but we use formulas of the form $\delta \to \theta$ such that
  $\Box\delta \in \Delta$ and $\theta \in J$.

  Before turning to the theorem and its proof, let us comment on the precise nature of
  the help provided by AI.
  We initially had a proof of the theorem as stated but with an additional assumption: \eqref{ax:Cd} was required to be in the ambient set of axioms $\Lambda$.
  When analysing our proof, the model GPT-6 Astra suggested a removal
  of this dependency together with a lightly modified version of our proof.
  We took this modified proof and polished it into the one below.

\begin{theorem}[\rocqdoc{Complepth.SL.Scott_Lemmon_34_one_diamond.html\#Scott_Lemmon_34_one_diamond_canonical}]\label{thm:3.14SL}
  The formula $(\axSL_{m,n,k,1})$ is canonical for all $m, n, k \in \mathbb{N}$.
\end{theorem}
\begin{proof}
  Let $\Lambda$ be an arbitrary set of axioms containing $(\axSL_{m,n,k,1})$.
  We prove that the canonical frame $\mo{F}_{\Lambda}$ satisfies
  $(\axSL_{m,n,k,1}\suff)$, hence validates $(\axSL_{m,n,k,1})$.

  Let $(\Gamma, I)$ and $(\Delta, J)$ be EP-theories such that
  $(\Gamma, I) R^n_{\Lambda} (\Delta, J)$.
  If $J = \emptyset$ then $(\Delta, J) R_{\Lambda} \expl_{\Lambda}$ and we are done.
  So suppose $J \neq \emptyset$, and for each $t \in \{ 0, \ldots, m \}$ define
  \begin{equation*}
    K_t := \{ \Diamond^{m-t}\Box^n(\delta \to \theta) \mid \Box\delta \in \Delta \text{ and } \theta \in J \}.
  \end{equation*}
  Since $L$ is nonempty and upward directed, the same holds for $K_t$.
  Then each $K_t$ is nonempty because $J$ is nonempty and $\Box\top \in \Delta$.
  Moreover, $K_t$ is upward directed: if
  $\Diamond^{m-t}\Box^n(\delta_1 \to \theta_1) \in K_t$ and
  $\Diamond^{m-t}\Box^n(\delta_2 \to \theta_2) \in K_t$
  then $\theta_1, \theta_2 \in J$, and since $J$ is upward directed
  there must exist some $\theta \in J$ such that $\theta_1 \vdash_{\Lambda} \theta$ and $\theta_2 \vdash_{\Lambda} \theta$.
  Moreover, we have $\Box(\delta_1 \wedge \delta_2) \in \Delta$
  because $\Box$ distributes over meets, so
  $(\delta_1 \wedge \delta_2) \to \theta \in L$.
  This implies
  \begin{equation*}
    \Diamond^{m-t}\Box^n(\delta_i \to \theta_i) \vdash_{\Lambda} \Diamond^{m-t}\Box^n((\delta_1 \wedge \delta_2) \to \theta)
  \end{equation*}
  for each $i \in \{ 1, 2 \}$, so $K_t$ is indeed upward directed.
  
  Define $w_1 := (\Gamma, K_1)$.
  To verify that this is an EP-theory, we need to show that
  $\Diamond\psi \notin \Gamma$ for every $\psi \in K_1$,
  i.e.~$\Diamond^m\Box^n(\delta \to \theta) \notin \Gamma$
  for any $\Box\delta \in \Delta$ and $\theta \in J$.
  So let $\Box\delta \in \Delta$ and $\theta \in J$ and
  suppose towards a contradiction that $\Diamond^m\Box^n(\delta \to \theta) \in \Gamma$.
  Then by $(\axSL_{m,n,k,1})$ we get $\Box^k\Diamond(\delta \to \theta) \in \Gamma$,
  hence $\Diamond(\delta \to \theta) \in \Delta$.
  Since (by $\axref{ax:Kd}$ and $\axref{rule:MP}$) we have
  \begin{equation*}
    \Box\delta, \Diamond(\delta \to \theta) \vdash_{\Lambda} \Diamond\theta,
  \end{equation*}
  this would imply $\Diamond\theta \in \Delta$,
  contradicting the fact that $(\Delta, J)$ is an EP-theory
  such that $\theta \in J$.
  So $w_1 = (\Gamma, K_1)$ is an EP-theory.
  
  Let $w_1' = (\Sigma_1, S_1)$ be an arbitrary EP-theory such that
  $(\Gamma, K_1) R_{\Lambda} (\Sigma_1, S_1)$.
  Then $\Sigma_1 \cap K_1 \neq \emptyset$, and this implies that
  $(\Sigma_1, K_2)$ is an EP-theory. Clearly $(\Sigma_1, S_1) \subsetsim (\Sigma_1, K_2)$.
  We take $w_2 := (\Sigma_1, K_2)$.
  Continuing this process (for arbitrary $w_2', w_3', \ldots$)
  yields a chain of EP-theories $w_3 := (\Sigma_2, K_3)$ up to $w_m := (\Sigma_{m-1}, K_m)$
  such that $\Sigma_t \cap K_t = \emptyset$ for all $t \in \{ 1, \ldots, m-1 \}$.

  Finally, let $(\Sigma_m, S_m)$ be such that $(\Sigma_{m-1}, K_m) R_{\Lambda} (\Sigma_m, S_m)$.
  Then $\Sigma_m \cap K_m = \emptyset$.
  (If $m = 0$ then we take $\Sigma_m = \Gamma$ and we have $K_m = K_0$,
  so $\Gamma \cap K_m = \Gamma \cap K_0 = \emptyset$ by the same argument
  used to prove that $(\Gamma, K_1)$ is an EP-theory.)
  As in Theorem~\ref{thm:34sl-can}, we take
  \begin{equation*}
    u := \begin{cases}
          (\Sigma_m, \emptyset) &\text{if $\Diamond\bot \in \Sigma_m$} \\
          (\Sigma_m, \{ \bot \}) &\text{otherwise} \\
        \end{cases}
  \end{equation*}
  
  Finally, we claim that
  \begin{equation}\label{eq:006}
    \Box^{-n}(\Sigma_m), \Box^{-1}(\Delta) \not\vdash_{\Lambda} J.
  \end{equation}
  Suppose towards a contradiction that this were not the case.
  Then
  we can find some $\Box^n\sigma \in \Sigma_m$, $\Box\delta \in \Delta$
  and $\theta \in J$ such that $\sigma, \delta \vdash_{\Lambda} \theta$.
  Then $\sigma \vdash_{\Lambda} \delta \to \theta$ and by definition
  $\delta \to \theta \in L$.
  This implies
  \begin{equation}\label{eq:007}
    \Box^n\sigma \vdash_{\Lambda} \Box^n(\delta \to \theta)
  \end{equation}
  and since $\Box^n\sigma \in \Sigma_m$ we get $\Box^n(\delta \to \theta) \in \Sigma_m$.
  But $\Box^n(\delta \to \theta) \in K_m$ and $\Sigma_m \cap K_m = \emptyset$,
  a contradiction.
  So~\eqref{eq:006} must hold, allowing us to use the Lindenbaum lemma to find a
  prime theory $\Pi$ containing $\Box^{-n}(\Sigma_m)$ and $\Box^{-1}(\Delta)$
  and disjoint from $J$. Extend $\Pi$ to an EP-theory $(\Pi, P)$ using
  Lemma~\ref{lem:prim-seg-exist}. Then $u R_{\Lambda} (\Pi, P)$
  and $(\Delta, J) R_{\Lambda} (\Pi, P)$,
  so taking $u' := (\Pi, P)$ gives the required world.
  This shows that $\mo{F}_{\Lambda}$ satisfies the frame condition
  $(\axSL_{m,n,k,1}\suff)$, as desired.
\end{proof}

\begin{example}
  The previous theorem proves canonicity of the following axioms
  that were not covered by the previous results yet:
  \begin{multicols}{2}
  \begin{enumerate}\itemindent=1.5em
    \myitem{$\mathsf{4_{\Diamond}}$}
          $\Diamond\Diamond \phi \to \Diamond \phi$
    \myitem{$\mathsf{pnp}$}\label{ax:pnp}
          $\Diamond\Box \phi \to \Diamond \phi$
    \myitem{$\mathsf{5_{\Diamond}}$} \label{ax:5d}
          $\Diamond \phi \to \Box\Diamond \phi$
    \myitem{$\mathsf{G}$}
          $\Diamond\Box \phi \to \Box\Diamond \phi$
  \end{enumerate}
  \end{multicols}
\noindent
  The name~\axref{ax:pnp} reflects the intuition that the axiom describes: if something is \emph{p}ossibly \emph{n}ecessary, then it must be \emph{p}ossible.
\end{example}

\begin{example}
  In~\cite{CaiMetRodTuy22}, one-variable fragments of first-order
  logics are investigated. One such logic can be obtained by extending
  $\CK$ with the axioms
  $\axref{ax:Cd}, \axref{ax:Tb}, \axref{ax:Td},
  \axref{ax:5d}, \axref{ax:5b}$ and $\axref{ax:lc}$.
  At this point, we have established that all these axioms are
  canonical. Therefore, we know that the logic is sound and strongly
  complete with respect to a suitable class of frames.
\end{example}

\begin{example}
  Illustrating how we can combine preceding results, we cover constructive variants of all
  logics in the modal $\mathsf{S5}$~cube, over $\CK$, $\IK$ and logics in between~\cite{strasburger_cut_2013,arisaka_nested_2015}.
  This cube is obtained by considering combinations of the axiom ($\mathsf{D}$) and the ``recoupled'' axioms of~$\mathsf{S5}$.
  More specifically, we consider extensions by combinations of the following axioms:
  \begin{multicols}{2}
  \begin{enumerate}\itemindent=2em
    \myitem{$\mathsf{D}$}
        $\Box \phi \to \Diamond \phi$
    \myitem{$\mathsf{T}$}
          $(\Box \phi \to \phi)
            \AND
          (\phi \to \Diamond \phi)$
    \myitem{$\mathsf{B}$}
          $(\phi \to \Box \Diamond \phi)
            \AND
          (\Diamond \Box \phi \to \phi)$
    \myitem{$\mathsf{4}$}
          $(\Box \phi \to \Box\Box \phi)
            \AND
          (\Diamond \Diamond \phi \to \Diamond \phi)$
    \myitem{$\mathsf{5}$}
          $(\Diamond \Box \phi \to \Box\phi)
            \AND
          (\Diamond \phi \to \Box \Diamond \phi)$
  \end{enumerate}
  \end{multicols}
  \noindent
    This naturally gives 31 different combinations. However, in both classical and intuitionistic settings,
    some combinations coincide and we obtain only 14 distinct logics through the known equivalences.
\end{example}

  At this point, a natural question is whether we can increase the exponent $\ell$ beyond $1$. It turns out that this is not in general the case.
  This can be shown using the \emph{density axiom}
  \begin{enumerate}
    \itemindent=2em
    \myitem{$\mathsf{c4}_{\Diamond}$}\label{ax:dend}
          $\Diamond p \to \Diamond\Diamond p$.
  \end{enumerate}
  With the help of AI, we were able to obtain the following theorem.
  A proof is given in Appendix~\ref{app:exm}.

\begin{restatable}[\rocqdoc{Complepth.SL.limit.Diamond_density_noncanonicity.html\#Diamond_density_not_canonical}]{theorem}{thmnoncan}\label{thm:non-can}
  The axiom $\axref{ax:dend}$ is not canonical.
\end{restatable}

\section{Conclusion}\label{sec:ccl}
We have developed a canonical model construction for constructive modal logics and used it to establish canonicity and completeness results for several families of extensions. 
In particular, the construction yields canonicity for
extensions of any of the well-known intuitionistic modal logics
$\CK$, $\WK$ and $\IK$ with $\CK$-Sahlqvist formulas, superintuitionistic axioms and suitable Scott–Lemmon axioms.
This provides a uniform approach to completeness results,
covering many logics and axioms found in the literature.

If a logic $\mathsf{L}$ extends $\WK$, i.e.~in the presence of the axiom $\Diamond\bot \to \bot$,
the exploding world of the canonical model becomes an isolated world with respect
to the modal accessibility relation. Moreover, the exploding world does not affect
the satisfaction of intuitionistic connectives.
Together, these two observations imply that we can remove
the exploding world to find a birelational model without exploding
worlds for $\mathsf{L}$ that still invalidates any underivable consecution.
Therefore all results in this paper transfer to the setting of
extensions of $\WK$ and birelational $\WK$-frames
(i.e.~frames without exploding worlds).

We believe that in a similar vein one can transfer the results of this paper
to modal extensions of minimal logic~\cite{prawitz_natural_1965,dalmonte_minimal_2025} where the principle of explosion~$\BOT \IMP \phi$ is rejected.
In this case, one would need to relax the restrictions imposed on exploding worlds.

Another avenue for further research is to deepen the semantic study of constructive modal logics. Which classes of logic have the finite model property?
Can we understand constructive modal logics such as $\CK$ as fragments of
suitable intuitionistic first-order logics as has been done for $\IK$~\cite{GroMarSte26}?
Can we extend the proof from~\cite{almeida_fischer-servi_2026} that shows that $\IK$ does not have interpolation to other constructive modal logics?

Finally, the semantics presented here could provide a good base for a labelled sequent calculus for constructive modal logic in the style of~\cite{marin_fully_2021}.
As it stands, most extensions of constructive modal logic do not have a cut-free proof theory. Using our semantic framework, the labelled approach may be able to achieve such a result uniformly.

\bibliography{biblio.bib}{}
\bibliographystyle{plain}

\clearpage
\appendix
\section{The limits of canonicity}\label{app:exm}

  The goal of this appendix is to prove Theorem~\ref{thm:non-can},
  i.e.~to show that the density axiom $\axref{ax:dend}$ is not
  canonical.
  In the process, we freely use the algebraic semantics for $\CK$
  as described in e.g.~\cite[Section~2.2]{GroShiClo26},
  and we assume basic knowledge of Boolean algebras and ultrafilters.
  The key idea of the proof was provided by AI.
  
  More precisely, we take $\Lambda=\{\axref{ax:dend}\}$~(\rocqdoc{Complepth.SL.limit.Diamond_density_interpretation.html\#density_schemes})
  and prove that the canonical frame $\mo{F}_{\Lambda}$
  does not validate this axiom~(\rocqdoc{Complepth.SL.limit.Diamond_density_noncanonicity.html\#density_canonical_frame_refutes_density}).
  To this end, we need to construct a valuation $V$ for $\mo{F}_{\Lambda}$ 
  and identify a point $w\in W_{\Lambda}$ such that $(\mo{F}_{\Lambda},V),w\not\Vdash\Diamond p\to\Diamond\Diamond p$.
  To construct $V$ and identify $w$, we proceed via the following steps:
  \begin{enumerate}
    \item Construct a suitable Boolean algebra $\alg{A}$ and extend
          this to a CK-algebra.
    \item Define a surjective assignment $\sigma : \Prop \to \alg{A}$~(\rocqdoc{Complepth.SL.limit.Diamond_density_interpretation.html\#density_atom_name_exists}),
          which extends to $\sigma : \Lan \to \alg{A}$.
          Then for each ultrafilter $u$ of $\alg{A}$ we define a prime
          theory by
          $\Gamma_u := \{ \phi \in \Lan \mid \sigma(\phi) \in u \}$.
    \item For EP-theories of the form $(\Gamma_u,I)$, we describe
          their $R_{\Lambda}$-successors.
    \item Using these tools, we finally define the valuation $V$
          such that a suitable EP-theory of the form
          $(\Gamma_u, I)$ satisfies $\Diamond p$ but not $\Diamond\Diamond p$~(\rocqdoc{Complepth.SL.limit.Diamond_density_noncanonicity.html\#density_counterworld}).
  \end{enumerate}

\begin{definition}[\rocqdoc{Complepth.SL.limit.Diamond_density_interpretation.html\#density_element}]
  Let $\alg{2}$ be the two-element Boolean algebra with elements $0$ and $1$, and
  let $\FC(\mathbb{N})$ be the Boolean subalgebra of $\mathcal{P}(\mb{N})$
  whose elements are the finite and co-finite subsets of $\mb{N}$.
  Define the Boolean algebra $\alg{A}$ as the product
  \begin{equation*}
    \alg{A} := \alg{2} \times \FC(\mathbb{N}) \times \FC(\mathbb{N}).
  \end{equation*}
\end{definition}

  Elements of $\alg{A}$ look like $(\epsilon, b, c)$, where
  $\epsilon \in \{ 0, 1 \}$ and $b, c$ are finite or co-finite subsets
  of $\mb{N}$. We write $\top_{\alg{A}}$ and $\bot_{\alg{A}}$ for the
  top and bottom elements of $\alg{A}$.
  Besides, note that $\alg{A}$ is countable, because it is the product
  of three countable Boolean algebras.

  Since $\alg{A}$ arises as the (finite) product of Boolean algebras,
  Stone duality yields a bijective correspondence between the ultrafilters
  of $\alg{A}$ and the disjoint union of the ultrafilters of its components.
  A routine verification shows that an ultrafilter of $\FC(\mb{N})$
  is either the Fr\'{e}chet filter (i.e.~the ultrafilter consisting of
  all co-finite sets) or a principal ultrafilter, i.e.~of the form $\{ b \in \FC(\mb{N}) \mid n \in b \}$
  for some natural number $n$.
  The Boolean algebra $\alg{2}$ has only one ultrafilter: $\{ 1 \}$.
  Therefore, the collection $\uf(\alg{A})$ of ultrafilters of $\alg{A}$ 
  consists of the following sets~(\rocqdoc{Complepth.SL.limit.Diamond_density_algebra.html\#density_point}), where $n$ ranges over $\mb{N}$:
  \begin{align*}
    E &= \{ (\epsilon, b, c) \in \alg{A} \mid \epsilon = 1 \} \\
    B_n &= \{ (\epsilon, b, c) \in \alg{A} \mid n \in b \}
      & C_n &= \{ (\epsilon, b, c) \in \alg{A} \mid n \in c \} \\
    B_{\infty} &= \{ (\epsilon, b, c) \in \alg{A} \mid b \text{ is co-finite} \}
      & C_{\infty} &= \{ (\epsilon, b, c) \in \alg{A} \mid c \text{ is co-finite} \}
  \end{align*}
  (In Rocq, each $a \in \alg{A}$ is represented by the clopen set
  $\{u \in \uf(\alg{A}) \mid a \in u\}$~(\rocqdoc{Complepth.SL.limit.Diamond_density_algebra.html\#density_clopen}).)

  Next, we extend $\alg{A}$ to a CK-algebra~(\rocqdoc{Complepth.SL.limit.Diamond_density_interpretation.html\#density_ck_algebra}).
  It suffices to give two unary operators $\Box, \Diamond$ satisfying
  the following laws for all $a, a' \in \alg{A}$.
  \begin{equation*}
    \Box\top = \top \qquad
    \Box(a \wedge a') = \Box a \wedge \Box a' \qquad
    \Diamond(a \wedge a') \leq \Diamond a \qquad
    \Box a \wedge \Diamond a' \leq \Diamond (a \wedge a')
  \end{equation*}

\begin{definition}
  Define operators $\Box\,\mbox{(\rocqdoc{Complepth.SL.limit.Diamond_density_algebra.html\#density_box})},
  \Diamond\,\mbox{(\rocqdoc{Complepth.SL.limit.Diamond_density_algebra.html\#density_diamond})} : \alg{A} \to \alg{A}$ by:
  \begin{equation*}
    \Box a := 
      \begin{cases}
        \top_{\alg{A}} &\text{if } a = \top_{\alg{A}} \\
        \bot_{\alg{A}} &\text{otherwise}
      \end{cases}
    \qquad\text{and}\qquad
    \Diamond(\epsilon, b, c) :=
      \begin{cases}
        (1, b \cap c, b \cap c) &\text{if } b \cap c \neq \emptyset \\
        (0, b \cap c, b \cap c) &\text{otherwise } \\
      \end{cases}
  \end{equation*}
\end{definition}

\begin{lemma}[\rocqdoc{Complepth.SL.limit.Diamond_density_interpretation.html\#density_algebra_validates}]
  The tuple $(\alg{A}, \Box, \Diamond)$ is a CK-algebra that
  validates $\axref{ax:dend}$.
\end{lemma}
\begin{proof}
  We verify that $(\alg{A}, \Box, \Diamond)$ is a CK-algebra.
  We have $\Box\top_{\alg{A}} = \top_{\alg{A}}$
  and $\Box(a \wedge a') = \Box a \wedge \Box a'$ by definition.
  The definition of $\Diamond$ entails that
  $\Diamond(a \wedge a') \leq \Diamond a$ for any $a, a' \in \alg{A}$.
  For the last inequation, if $a \neq \top_{\alg{A}}$ then
  $\Box a = \bot_{\alg{A}}$ so that
  \begin{equation*}
    \Box a \wedge \Diamond a'
      = \bot \wedge \Diamond a'
      = \bot
      \leq \Diamond(a \wedge a').
  \end{equation*}
  If $a = \top_{\alg{A}}$ then
  \begin{equation*}
    \Box a \wedge \Diamond a'
      = \top_{\alg{A}} \wedge \Diamond a'
      = \Diamond a'
      = \Diamond(\top_{\alg{A}} \wedge a')
      = \Diamond(a \wedge a').
  \end{equation*}
  So we do indeed get a CK-algebra.
  Finally, we note that $\Diamond\Diamond a = \Diamond a$ for all $a \in \alg{A}$~(\rocqdoc{Complepth.SL.limit.Diamond_density_algebra.html\#density_diamond_idempotent}),
  hence $(\alg{A}, \Box, \Diamond)$ validates (every substitution
  instance of) $\axref{ax:dend}$.
\end{proof}

  Since $(\alg{A}, \Box, \Diamond)$ validates $\axref{ax:dend}$,
  $\CK \oplus \axref{ax:dend}$ is sound with respect to this algebra~(\rocqdoc{Algebra.Algebraic_completeness.algebra_soundness.html\#algebra_degree_soundness}).
  Moreover, because $\alg{A}$ is countable, we may use it to index the
  proposition letters as
  \begin{equation*}
    \Prop = \{ p \} \cup \{ q_a \mid a \in \alg{A} \}.
  \end{equation*}

\begin{definition}[\rocqdoc{Complepth.SL.limit.Diamond_density_interpretation.html\#density_atom}]
  Define the assignment $\sigma$ by
  \begin{equation*}
    \sigma
      : \Prop \to A
      : \begin{cases}
          p \mapsto \bot_{\alg{A}} \\
          q_a \mapsto a
        \end{cases}
  \end{equation*}
  This naturally extends to a map $\Lan \to \alg{A}$ that we will also denote
  by $\sigma$~(\rocqdoc{Complepth.SL.limit.Diamond_density_interpretation.html\#density_eval}). Moreover, for $I \subseteq \Lan$ we abbreviate
  $\sigma[I] := \{ \sigma(\phi) \mid \phi \in I \}$.
\end{definition}

  We now combine the assignment $\sigma$ and the ultrafilters of
  $\alg{A}$ to define certain prime theories.

\begin{definition}[\rocqdoc{Complepth.SL.limit.Diamond_density_interpretation.html\#density_point_theory}]
  For each ultrafilter $u$, define
  \begin{equation*}
    \Gamma_u := \{ \phi \in \Lan \mid \sigma(\phi) \in u \}.
  \end{equation*}
  Also, let $\mc{T} := \sigma^{-1}(\top_{\alg{A}}) = \{ \phi \in \Lan \mid \sigma(\phi) = \top_{\alg{A}} \}$ be the set of formulas that
  are mapped by $\sigma$ to the top element of $\alg{A}$.
\end{definition}

  Distinct ultrafilters give distinct theories~(\rocqdoc{Complepth.SL.limit.Diamond_density_classification.html\#density_points_separate}), since $q_a \in \Gamma_u$
  exactly when $a \in u$.
  We collect some further properties of the $\Gamma_u$.

\begin{lemma}\label{lem:Gu} \
  \begin{enumerate}
    \item \label{it:Gu-1}
          If $u \in \uf(\alg{A})$ is an ultrafilter, then 
          $\Gamma_u$ is a proper prime theory~$(\rocqdoc{Complepth.SL.limit.Diamond_density_interpretation.html\#density_point_closed},\rocqdoc{Complepth.SL.limit.Diamond_density_interpretation.html\#density_point_prime})$.
    \item \label{it:Gu-2}
          For each $u \in \uf(\alg{A})$, $\Gamma_u$
          is maximal among proper prime theories~$(\rocqdoc{Complepth.SL.limit.Diamond_density_frame.html\#density_point_maximal})$ \\
          and $\Box^{-1}(\Gamma_u) = \mc{T}$~$(\rocqdoc{Complepth.SL.limit.Diamond_density_frame.html\#density_box_inverse})$.
    \item \label{it:Gu-3}
          If $\Delta$ is an arbitrary proper prime theory containing $\mc{T}$ \\
          then $\Delta = \Gamma_v$ for some $v \in \uf(\alg{A})$~$(\rocqdoc{Complepth.SL.limit.Diamond_density_classification.html\#density_classify})$.
    \item \label{it:Gu-4}
          Let $u \in \uf(\alg{A})$ and let $(\Gamma_u, I), (\Delta, J) \in W_{\Lambda}$ be two EP-theories. Then
          \begin{equation*}
            (\Gamma_u, I) R_{\Lambda} (\Delta, J)
              \iff \Delta = \Gamma_v \text{ for some } v \in \uf(\alg{A})
              \text{ such that } v \cap \sigma[I] = \emptyset. \quad(\rocqdoc{Complepth.SL.limit.Diamond_density_frame.html\#density_modal_successors})
          \end{equation*}
  \end{enumerate}
\end{lemma}
\begin{proof}
  (1) \; We start by showing that $\Gamma_u$ is a proper prime theory.
    For deductive closure, suppose $\Gamma_u \vdash_{\Lambda} \phi$.
    Then by compactness there exist $\psi_1, \ldots, \psi_n \in \Gamma_u$
    such that $\psi_1, \ldots, \psi_n \vdash_{\Lambda} \phi$.
    By definition we have $\sigma(\psi_i) \in u$ for each $i \in \{ 1, \ldots, n \}$,
    hence $\sigma(\psi_1 \wedge \cdots \wedge \psi_n) \in u$.
    Then we have
    $\psi_1 \wedge \cdots \wedge \psi_n \vdash_{\Lambda} \phi$
    so by soundness of $\CK\oplus\eqref{ax:dend}$ with respect to its algebraic semantics
    we find $\sigma(\psi_1 \wedge \cdots \wedge \psi_n) \leq \sigma(\phi)$.
    Therefore $\sigma(\phi) \in u$, hence $\phi \in \Gamma_u$.

    Next, to see that $\Gamma_u$ is prime, let $\phi \vee \psi \in \Gamma_u$.
    Then $\sigma(\phi) \vee \sigma(\psi) = \sigma(\phi \vee \psi) \in u$,
    so since $u$ is an ultrafilter we must have $\sigma(\phi) \in u$
    or $\sigma(\psi) \in u$. Therefore $\phi \in \Gamma_u$ or $\psi \in \Gamma_u$.
    Finally, $\Gamma_u$ is proper because the fact that $u$ is an ultrafilter 
    entails $\sigma(\bot) = \bot_{\alg{A}} \notin u$, so $\bot \notin \Gamma_u$.

  \medskip\noindent
  (2)
    To see that $\Gamma_u$ is maximal among the proper prime theories,
    let $\Delta$ be an arbitrary prime theory such that $\Gamma_u \subsetneq \Delta$. Then we can find some $\phi \in \Delta$ such that
    $\phi \notin \Gamma_u$.
    This means that $\sigma(\phi) \notin u$, and hence
    $\sigma(\neg\phi) = \neg\sigma(\phi) \in u$.
    Therefore $\neg\phi \in \Gamma_u \subseteq \Delta$,
    hence $\Delta = \Lan$.

    For the second statement, we compute
    \begin{align*}
      \Box^{-1}(\Gamma_u)
        &= \{ \phi \in \Lan \mid \Box\phi \in \Gamma_u \} \\
        &= \{ \phi \in \Lan \mid \sigma(\Box\phi) \in u \} \\
        &= \{ \phi \in \Lan \mid \Box \sigma(\phi) \in u \} \\
        &= \{ \phi \in \Lan \mid \sigma(\phi) = \top_{\alg{A}} \} \\
        &= \mc{T}
    \end{align*}
    In the third equality we use the fact that $\Box a = \top_{\alg{A}}$
    if and only if $a = \top_{\alg{A}}$, and $\bot_{\alg{A}}$ otherwise.

  \medskip\noindent
  (3) \;
    Next, let $\Delta$ be an arbitrary proper prime theory such that $\mc{T} \subseteq \Delta$.
    We first show that $\Delta \subseteq \Gamma_v$ for some ultrafilter $v$.
    Suppose towards a contradiction that $\Delta \not\subseteq \Gamma_v$
    for every ultrafilter $v$.
    Then in particular $\Delta \not\subseteq \Gamma_{B_{\infty}}$
    and $\Delta \not\subseteq \Gamma_{C_{\infty}}$,
    so we can find $\phi, \psi \in \Delta$ such that
    $\phi \notin \Gamma_{B_{\infty}}$ and $\psi \notin \Gamma_{C_{\infty}}$.
    Then the second component of $\sigma(\phi)$ and the third component of $\sigma(\psi)$ are finite. Consequently, both the second and third components of $\sigma(\phi\wedge\psi)$ are finite. By the above characterisation of the ultrafilters of $\mathbf A$, this means that $\phi\wedge\psi$ belongs to only finitely many theories of the form $\Gamma_v$.
    For each of these, choose a formula in $\Delta \setminus \Gamma_v$. 
    Conjoining them with $\phi \wedge \psi$ gives a formula $\chi \in \Delta$ that belongs to no $\Gamma_v$. 
    Hence $\sigma(\chi) = \bot_{\alg{A}}$, so
    $\neg\chi \in \mc{T} \subseteq \Delta$, contradicting the fact that $\Delta$ is proper.

    So there exists some $v$ with $\Delta \subseteq \Gamma_v$.
    Let $\theta \in \Gamma_v$.
    Since $\alg{A}$ is Boolean, $\theta \vee \neg\theta \in \mc{T} \subseteq \Delta$.
    As $\neg\theta \notin \Gamma_v$, we also have $\neg\theta \notin \Delta$.
    Primeness gives $\theta \in \Delta$, hence $\Delta = \Gamma_v$.
    
  \medskip\noindent
  (4) \; 
  Suppose $(\Gamma_u, I) R_{\Lambda} (\Delta, J)$.
  Since $\Diamond\bot_{\alg{A}} = \bot_{\alg{A}}$, we have
  $\Diamond\bot \notin \Gamma_u$, so the EP-theory condition gives $I \neq \emptyset$.
  As $I \cap \Delta = \emptyset$, $\Delta$ is proper.
  Moreover, $\mc{T} = \Box^{-1}(\Gamma_u) \subseteq \Delta$, so by
  Item~\eqref{it:Gu-3} $\Delta = \Gamma_v$ for some ultrafilter $v \in \uf(\alg{A})$.
  Moreover, $\emptyset = I \cap \Delta = I \cap \Gamma_v$,
  so by definition of $\Gamma_v$ we must have $\sigma(\phi) \notin v$
  for all $\phi \in I$, i.e.~$\sigma[I] \cap v = \emptyset$.
  For the converse, suppose $\Delta = \Gamma_v$ is as specified.
  Then $\Box^{-1}(\Gamma_u) = \mc{T} \subseteq \Gamma_v$ by
  Item~\eqref{it:Gu-2} and the definition of $\Gamma_v$.
  By assumption $v \cap \sigma[I] = \emptyset$,
  so the definition of $\Gamma_v$ implies $I \cap \Gamma_v = \emptyset$,
  hence $(\Gamma_u, I) R_{\Lambda} (\Gamma_v, J) = (\Delta, J)$,
  as desired.
\end{proof}

\begin{definition}[\rocqdoc{Complepth.SL.limit.Diamond_density_noncanonicity.html\#density_valuation}]\label{def:counter-val}
  For the letter $p$ fixed above, define the valuation $V$ for $\mo{F}_{\Lambda}$ by
  \begin{equation*}
     V(p) := \{ (\Gamma_u, I) \in W_{\Lambda} \mid u = B_{\infty} \text{ or } u = C_n \text{ for some } n \in \mb{N} \}
    \cup \{ \expl_{\Lambda} \}
  \end{equation*}
  and $V(q) := \{ \expl_{\Lambda} \}$ for all other proposition letters.
  Let $\mo{M} = (\mo{F}_{\Lambda}, V)$~(\rocqdoc{Complepth.SL.limit.Diamond_density_noncanonicity.html\#density_countermodel}).
\end{definition}

  Then $V(p)$ is upward closed because each $\Gamma_u$ is a maximal
  proper prime theory.
  
  Recall that $E$ is the ultrafilter consisting of all elements
  $(\epsilon, b, c) \in \alg{A}$ such that $\epsilon = 1$.

\begin{lemma}[\rocqdoc{Complepth.SL.limit.Diamond_density_noncanonicity.html\#density_forces_diamond_at_point}]\label{lem:counter-sat}
  Let $u$ be an ultrafilter and $(\Gamma_u, I) \in W_{\Lambda}$.
  Then $\mo{M}, (\Gamma_u, I) \Vdash \Diamond p$ if and only if
  $u = E$.
\end{lemma}
\begin{proof}
  Suppose $u = E$.
  To show that $(\Gamma_u, I)$ forces $\Diamond p$,
  we need to prove that every intuitionistic successor has a modal
  successor in $V(p)$. Since $\Gamma_u$ is maximal among proper prime
  theories, every intuitionistic successor is of the form $\expl_{\Lambda}$
  or $(\Gamma_E, I')$. The former has itself as a modal successor in $V(p)$.
  So it suffices to show that every EP-theory of the form
  $(\Gamma_E, I)$ has a modal successor in $V(p)$.

  For every ultrafilter $v$, $(\Gamma_v,\{\bot\})$ is an EP-theory since
  $\Diamond\bot \notin \Gamma_v$. If $\sigma[I] \cap B_{\infty} = \emptyset$,
  then $(\Gamma_{B_{\infty}},\{\bot\})$ is a modal successor by
  Lemma~\ref{lem:Gu}\eqref{it:Gu-4}, and it satisfies $p$.
  Otherwise $\sigma(\phi) \in B_{\infty}$ for some $\phi \in I$.
  Let $\sigma(\phi) = (\epsilon, b, c) \in B_{\infty}$.
  Then $b$ is co-finite, so for any $n \in b$ we have
  $\sigma(\phi) \in B_n$. Pick such an $n$.
  We claim that
  \begin{equation}\label{eq:counter-S}
    \sigma[I] \cap C_n = \emptyset
  \end{equation}
  Then by Lemma~\ref{lem:Gu}\eqref{it:Gu-4} we obtain
  $(\Gamma_E, I) R_{\Lambda} (\Gamma_{C_n}, \{ \bot \})$ and
  $(\Gamma_{C_n}, \{ \bot \}) \in V(p)$ by definition, so we have our
  modal successor in $V(p)$.

  Suppose towards a contradiction that $\sigma[I] \cap C_n \neq \emptyset$.
  Then there exists some $\psi \in I$ such that $\sigma(\psi) \in C_n$.
  Since $I$ is upward directed, it must contain some $\chi$ 
  such that $\phi \vdash_{\Lambda} \chi$ and $\psi \vdash_{\Lambda} \chi$.
  This implies that $\sigma(\chi) \in B_n \cap C_n$.
  Let $\sigma(\chi) = (\epsilon, b, c)$.
  Then we have $n \in b \cap c$, so by definition
  \begin{equation*}
    \sigma(\Diamond\chi)
      = \Diamond\sigma(\chi)
      = (1, b \cap c, b \cap c) \in E
  \end{equation*}
  But then $\Diamond\chi \in \Gamma_E$ and $\chi \in I$,
  contradicting the assumption that $(\Gamma_E, I)$ is an EP-theory.
  We conclude that~\eqref{eq:counter-S} must hold.
  
  For the converse, suppose $u \neq E$.
  If $u = B_n$ or $u = C_n$ then we consider the EP-theory
  $(\Gamma_u, \{ q_a \})$, where $a = (1, \mb{N} \setminus \{ n \}, \mb{N}) \in \alg{A}$.
  This is an EP-theory because
  \begin{equation*}
    \sigma(\Diamond q_a) = \Diamond \sigma(q_a) = \Diamond a = (1, \mb{N} \setminus \{ n \}, \mb{N} \setminus \{ n \}).
  \end{equation*}
  This is not in $B_n$ or $C_n$, so $\Diamond q_a \notin \Gamma_{B_n}$
  and $\Diamond q_a \notin \Gamma_{C_n}$.
  Furthermore, we have $\sigma[\{ q_a \}] \cap v = \emptyset$
  if and only if $v = B_n$, so the only modal successors of
  $(\Gamma_u, \{ q_a \})$ are EP-theories of the form $(\Gamma_{B_n}, J)$.
  By definition, these are not in $V(p)$.
  Since $(\Gamma_u, I) \subsetsim (\Gamma_u, \{ q_a \})$, this shows
  that $\mo{M}, (\Gamma_u, I) \not\Vdash \Diamond p$.

  This leaves us with the cases for $u = B_{\infty}$ and $u = C_{\infty}$.
  In either case, define
  \begin{align*}
    a_n &:= (1, \mb{N}, \{ 0, \ldots, n \}) \in \alg{A} \\
    J &:= \{ \phi \in \Lan \mid \sigma(\phi) = a_n \text{ for some } n \in \mb{N} \}
  \end{align*}
  and consider $(\Gamma_u, J)$.
  Since $q_{a_n} \in J$ for every $n$, we have $\sigma[J] = \{a_n \mid n \in \mb{N}\}$.
  To see that $J$ is directed, take $\phi,\psi \in J$ with
  $\sigma(\phi) = a_n$ and $\sigma(\psi) = a_m$. Then
  \begin{equation*}
    \sigma(\phi \vee \psi) = a_n \vee a_m = a_{\max(n,m)}.
  \end{equation*}
  Thus $\phi \vee \psi \in J$, and both $\phi$ and $\psi$ derive this disjunction.
  Moreover, for $\phi \in J$ with $\sigma(\phi)=a_n$, we have
  $\sigma(\Diamond\phi) = \Diamond a_n$. Since the third component of $a_n$
  is finite, the same goes for the second and third components of $\Diamond a_n$.
  Thus $\Diamond\phi \notin \Gamma_{B_{\infty}}$ and $\Diamond\phi \notin \Gamma_{C_{\infty}}$.
  This shows that $(\Gamma_u, J)$ is an EP-theory for $u = B_{\infty}$ and $u = C_{\infty}$.

  Finally, we note that $\sigma[J] \cap v = \emptyset$
  if and only if $v = C_{\infty}$, so the only modal successors of
  $(\Gamma_u, J)$ are EP-theories of the form $(\Gamma_{C_{\infty}}, J')$.
  By definition, these are not in $V(p)$.
  Since $(\Gamma_u, I) \subsetsim (\Gamma_u, J)$, this shows
  that $\mo{M}, (\Gamma_u, I) \not\Vdash \Diamond p$.
\end{proof}

  We are finally ready to prove non-canonicity of the density axiom.

\thmnoncan*
\begin{proof}
  Consider the model $\mo{M} = (\mo{F}_{\Lambda}, V)$ constructed in
  Definition~\ref{def:counter-val} and let
  \begin{equation*}
    w := (\Gamma_E, \{ q_{(1, \emptyset, \emptyset)} \}) \in W_{\Lambda}.
  \end{equation*}
  This is an EP-theory since $\Diamond(1,\emptyset,\emptyset) = \bot_{\alg{A}}$.
  By Lemma~\ref{lem:counter-sat} we have $\mo{M}, w \Vdash \Diamond p$.
  By Lemma~\ref{lem:Gu}\eqref{it:Gu-4} all successors of $w$ are of the
  form $(\Gamma_u, J)$ for some ultrafilter $u$,
  and since $\sigma(q_{(1, \emptyset, \emptyset)}) = (1, \emptyset, \emptyset) \in E$
  we cannot have $u = E$.
  Therefore Lemma~\ref{lem:counter-sat} entails
  that no modal successor of $w$ satisfies $\Diamond p$.
  This implies $\mo{M}, w \not\Vdash \Diamond\Diamond p$,
  and hence $\mo{M} \not\models \Diamond p \to \Diamond\Diamond p$.
  So $\Diamond p \to \Diamond\Diamond p$ is not valid on $\mo{F}_{\Lambda}$.
\end{proof}

\end{document}